\documentclass[12pt,reqno]{amsart}
\usepackage{}
\usepackage{amsmath}
\usepackage{mathrsfs}
\usepackage{amssymb}
\usepackage{amsthm}
\usepackage{mathrsfs}
\usepackage[centertags]{amsmath}
\usepackage{amsfonts}
\usepackage[numbers,sort&compress]{natbib}
\usepackage{color}
\usepackage{extarrows}
\usepackage{fullpage}
\usepackage[colorlinks=true,  linkcolor=blue, citecolor=blue]{hyperref}
\input amssym.def
\input amssym.tex

\date{}

\newtheorem{Theorem}{Theorem}[section]

\newtheorem{Lemma}{Lemma}[section]
\newtheorem{Remark}{Remark}[section]

\newcommand\R{\mbox{\bf R}}
\newcommand\T{\mbox{\bf T}}
\newcommand\N{\mbox{\bf N}}
\newcommand\Z{\mbox{\bf Z}}

\newcommand\SR{\mbox{\scriptsize\bf R}}
\newcommand\SZ{\mbox{\scriptsize\bf Z}}
\newcommand\SN{\mbox{\scriptsize\bf N}}
\newcommand\ST{\mbox{\scriptsize\bf T}}

\newcommand{\definition}{{\lower .5ex
  \hbox{$\>\>\stackrel{\triangle}{=}\>\>$} }}
\newcommand\supp{\mathop{\rm supp}}



\allowdisplaybreaks
\begin{document}

\baselineskip=22pt
\thispagestyle{empty}

\begin{center}
{\Large \bf{The pointwise and probabilistic convergence problems related to  the
 Schr\"odinger operator on waveguide manifolds} }\\[1ex]

{ Xiangqian Yan\footnote{Email: yanxiangqian213@126.com}$^{a}$,\,
Yongsheng Li\footnote{Email:  yshli@scut.edu.cn}$^{a}$,\,Yajuan Zhao\footnote{Email: zhaoyj\_91@zzu.edu.cn}$^{b}$,\,Wei Yan\footnote{Email:  011133@htu.edu.cn}$^{c*}$}\\[1ex]

{$^a$School of Mathematics,
 South China University of Technology,}\\
 {Guangzhou, Guangdong 510640, P. R. China}\\[1ex]

{$^b$School of Mathematics and Statistics,
Zhengzhou University,}\\
{Zhengzhou, Henan 450001, P. R. China}\\[1ex]

{$^{c*}$School of Mathematics and Statistics, Henan
Normal University,}\\
{Xinxiang, Henan 453007, P. R. China}\\[1ex]

\end{center}
\noindent{\bf Abstract.}
This paper is devoted to  establishing the pointwise  convergence  and probabilistic convergence
 related to the
  Schr\"odinger operator on the waveguide manifolds
 $\mathbf{R}^{d}\times\mathbf{T}^{m}$
and probabilistic convergence of the density function of randomized operator    associated with
 the  Schr\"odinger operator
on $\mathbf{R}^{d}\times\mathbf{T}^{m}$. More precisely, the specific research content  is as follows.
Firstly,  by using the fact that
$\|f\|_{H_{x\in\mathbf{R}^{d} y\in \mathbf{T}^{m}}^{s}}=\left(\displaystyle\int_{\SR^{d}}
\sum\limits_{k\in \SZ^{m}}(1+|\xi|^{2}+|k|^{2})^{s}|\mathscr{F}_{xy}f(\xi,k)|^{2}d\xi\right)^{1/2}$, which
is viewed as a combination of $H^{s}(\mathbf{R}^{d}\times \mathbf{T}^{m})$ with $l^{2},$
 we present an alternative proof of Corollary 1.2 of  Bhimani and Choudhary \cite{BC2026}. Secondly,
 when $f\in L^{2}(\mathbf{R}^{d}\times\mathbf{T}^{m}),$
 we establish the probabilistic convergence
 related to the
  Schr\"odinger operator on the waveguide manifolds, thus, we
improve the result of Corollary 1.2 of  Bhimani and Choudhary \cite{BC2026} in the probabilistic sense.
When $\gamma_{0}$ is compact and self-adjoint and
\begin{eqnarray*}
&\|\gamma_{0}\|_{\mathfrak{S}^{2}}:=\left(\sum\limits_{n=1}^{\infty}
|a_{n}|^{2}\right)^{\frac{1}{2}}<\infty,
\end{eqnarray*}
 where $(a_{n}^{2})_{n}$ denote the the eigenvalues of the operator $\gamma_{0}^{\ast}\gamma_{0}$,
     we establish the probabilistic convergence
 of density function  of  randomized operator  associated with
 the  Schr\"odinger operator
on $\mathbf{R}^{d}\times\mathbf{T}^{m}$. Thus, our result improves Corollary 1.10 of
Bhimani and Choudhary \cite{BC2026} in the probabilistic sense.
The key ingredients are the randomization of
single function and the full randomization of compact operators.

\bigskip

\noindent {\bf Keywords}:   Schr\"odinger operator; Waveguide manifolds;
Pointwise convergence problem; Probabilistic convergence problem; Schatten space
\medskip

\medskip
\noindent {\bf Corresponding Author:} Wei Yan

\medskip
\noindent {\bf Email Address:} 011133@htu.edu.cn
\medskip

\noindent {\bf MSC2020-Mathematics Subject Classification}: 35Q41, 47B10

\leftskip 0 true cm \rightskip 0 true cm

\newpage

\baselineskip=20pt

\bigskip
\bigskip
\tableofcontents

\section{Introduction and the main results}
\bigskip

\setcounter{Theorem}{0} \setcounter{Lemma}{0}\setcounter{Definition}{0}\setcounter{Proposition}{1}

\setcounter{section}{1}

In this paper, we investigate the pointwise  convergence and probabilistic convergence
 problems of the single-particle  Schr\"odinger equation on the waveguide manifolds
\begin{eqnarray}
&&iu_{t}+\Delta u=0,\, t\in\R, (x,y)\in \R^{d}\times\T^{m},\label{1.01}\\
&&u(0,x,y)=f(x,y)\label{1.02}
\end{eqnarray}
and the probabilistic convergence problem associated with   the  Schr\"odinger
 equation with infinitely many particles on the waveguide manifolds
\begin{eqnarray}
&&i\frac{du_{n}}{dt}+\Delta u_{n}=0,
\,n\in \mathbf{N}^{+}, (x,y)\in\R^{d}\times\T^{m},\,t\in \R,\label{1.03}\\
&&u_{n}(0,x,y)=f_{n}(x,y),\label{1.04}
\end{eqnarray}
where $(f_{n})_{n=1}^{\infty}$ denotes an orthonormal system in
$L^{2}(\mathbf{R}^{d}\times\mathbf{T}^{m})$.
We  define
\begin{eqnarray*}
&&\gamma_{0}:=\sum_{n=1}^{\infty}a_{n}|f_{n}\rangle\langle f_{n}|,
\end{eqnarray*}
where $a_{n}$ is the eigenvalue of the operator $\gamma_{0}$,
 and $|u\rangle\langle v| f\rightarrow\langle v,f\rangle u=u\int\overline{v}f dx$.
Then
\begin{eqnarray}
&\gamma(t):=e^{it\Delta}\gamma_{0}
e^{-it\Delta}=\sum\limits_{n=1}^{\infty}a_{n}
\left|e^{it\Delta}f_{n}\right\rangle\left\langle
 e^{it\Delta}f_{n}\right|\label{1.05}
\end{eqnarray}
satisfies
\begin{eqnarray}
&&i\frac{d\gamma(t)}{dt}=\left[-\Delta, \gamma\right], \label{1.06}\\
&&\gamma(0)=\gamma_{0}.\label{1.07}
\end{eqnarray}
From \eqref{1.05}, we derive the kernel of $\gamma(t)$ as follows:
\begin{eqnarray}
&K(x,y,z,z_{1},t)=\sum\limits_{n=1}^{\infty}a_{n}
\left(e^{it\Delta}f_{n}\right)(t,x,y)\overline
{\left(e^{it\Delta}f_{n}\right)}(t,z,z_{1}).\label{1.08}
\end{eqnarray}
It follows from \eqref{1.08} that the density function of $\gamma(t)$ is
\begin{eqnarray*}
&&\rho_{\gamma(t)}
=K(x,y,x,y,t)=\sum\limits_{n=1}^{\infty}a_{n}
\left|e^{it\Delta}f_{n}\right|^{2}.
\end{eqnarray*}

\subsection{The pointwise convergence of the single-particle Schr\"odinger equation}
The pointwise convergence problem for the single-particle
 Schr\"odinger equation was
first posed by Carleson \cite{C1979}. Specifically, for a given
$f\in H^{s}$,  what is the optimal indices of $s$ that ensures
\begin{eqnarray}
&&\lim_{t\rightarrow0}e^{it\Delta}f(x)=f(x), \label{1.09}
\end{eqnarray}
where $e^{it\Delta}f$ is the solution to
\begin{eqnarray*}
&&iu_{t}+\Delta u=0,\\
&&u(0,x)=f(x).
\end{eqnarray*}
For $f\in H^{s}(\mathbf{R})$, Carleson \cite{C1979} proved that
\eqref{1.09} holds when $s\geq 1/4$.
For $f\in H^{s}(\mathbf{R}^{d})(d\geq 1)$, Dahlberg and Kenig \cite{DK1982}
showed that \eqref{1.09} fails when $s<1/4$.
For $d\geq 2$, Sj\"olin \cite{S1987} and Vega \cite{V1988} proved that
\eqref{1.09} holds for $s>1/2$.
Subsequently, when $f\in H^{s}(\R^{2})(s>3/8)$,  Lee \cite{L2006} proved that (\ref{1.09}) is valid.
When $f\in H^{s}(\R^{d})(s>\frac{1}{2}-\frac{1}{4d},d\ge 3)$,     Bourgain \cite{B2013}
proved that (\ref{1.09}) is valid.
Later, for $d\geq 2$, Bourgain \cite{B2016} constructed counterexamples
showing that \eqref{1.09} fails when $s<d/(2(d+1))$.
Very recently,   when $f\in H^{s}(\R^{2})(d\ge 2,s>d/(2(d+1))$,   Du and her co-authors \cite{DGL2017,DZ2019} proved that
\eqref{1.09} holds.
In  the periodic setting,  for $f\in H^{s}(\mathbf{T})(s>1/3)$,    Moyua and Vega \cite{MV2008} established
\eqref{1.09}.  For $f\in H^{s}(\mathbf{T}^{d})(d\geq 1)(s>d/(d+2)),$
Compaan et al. \cite{CLS2021} proved that
\eqref{1.09} holds.
Very recently, for $f\in H^{s}(\mathbf{R}^{d}\times\mathbf{T}^{m})(d,m\geq 1, s>(d+m)/(d+m+2))$, Bhimani and Choudhary \cite{BC2026} established
\eqref{1.09}. For other results about the pointwise
convergence for the Schr\"odinger equation,
we refer the readers to
\cite{B1995,C1982,CLV2012,DG,D2017,DGLZ2018,EY2026,
LR,LR2017,S,Z2014, YZY2022}.

\subsection{The probabilistic convergence of the single-particle Schr\"odinger equation}

Recently, Compaan et al. \cite{CLS2021} studied the probabilistic
convergence problem of the single-particle Schr\"odinger equation with
 random data on $\R^{d}$ and $\T^{d}$ by applying the random data technique,
  which was proposed by Lebowitz et al. \cite{LRS1988} and Bourgain \cite{B1994,B1996}
   and subsequently developed by Burq-Tzvetkov \cite{BT2007,BT2008,BT2008II}.
   Following this approach, Wang et al. \cite{WYY2021} and Yan et al. \cite{YZY2022}
    investigated the probabilistic convergence problem
of the single-particle Schr\"odinger equation with random data on
$\mathbf{R}^{d}$, $\mathbf{T}^{d}$
  and $\Theta=\{x\in\R^{3}:|x|<1\}$, respectively.

\subsection{The pointwise convergence of the Schr\"odinger equation with infinitely many particles}
The pointwise convergence problem of the Schr\"odinger equation with
infinitely many particles can be stated as follows. Specifically, let
$\gamma_{0}\in \mathfrak{S}^{\beta}(\dot{H}^{s})$ be compact and self-adjoint.  What is the range of $\beta$ and $s$ that ensures
\begin{eqnarray}
&&\lim_{t\rightarrow0}\rho_{\gamma}=\rho_{\gamma_{0}}, \label{1.010}
\end{eqnarray}
where
\begin{eqnarray*}
&&\rho_{\gamma(t)}
=\sum\limits_{n=1}^{\infty}a_{n}
\left|e^{it\Delta}f_{n}\right|^{2},\,\rho_{\gamma_{0}}=\sum\limits_{n=1}^{\infty}a_{n}
\left|f_{n}\right|^{2}
\end{eqnarray*}
and $(f_{n})_{n=1}^{\infty}$ denotes an orthonormal system in
$\dot{H}^{s}$.
For $\gamma_{0}\in\mathfrak{S}^{\beta}(\dot{H}^{1/4}(\mathbf{R}))$,
Bez et al. \cite{BLN2020} proved that \eqref{1.010} holds when $\beta<2$.
For $\gamma_{0}\in\mathfrak{S}^{\beta}(\dot{H}^{s}(\mathbf{R}^{d}))$ with
$d\geq 1$, Bez et al.  \cite{BKS2024} established \eqref{1.010} under the
conditions $1\le\beta<d/(d-2s)$ and $s\ge d/4$.
For $\gamma_{0}\in\mathfrak{S}^{\beta}(\dot{H}^{s}(\T^{m}))$
 with $m\geq1$, Bhimani and Choudhary \cite{BC2026} established
\eqref{1.010} under the
conditions $1\le\beta<2$ and $\frac{m}{4}+\frac{m}{2(m+2)}<s< \frac{m}{2}$.
Furthermore, for $\gamma_{0}\in\mathfrak{S}^{\beta}(\dot{H}^{s}(\mathbf{R}^{d}\times\T^{m}))$
 with $d,m\geq1$, Bhimani and Choudhary \cite{BC2026} established
\eqref{1.010} provided $1\le\beta<2$ and $\frac{d+m}{4}+\frac{d+m}{2(d+m+2)}<s< \frac{d+m}{2}$.

\subsection{The probabilistic convergence of the Schr\"odinger equation with infinitely many particles}
The technique of full randomization for compact operators on
$\mathbf{R}$ was introduced in Hadama and Yamamoto \cite{HY}.
Subsequently, Yan et al. \cite{YDHXY2024} applied this full randomization
method to investigate the probabilistic convergence problem of the density
function for the infinite-particle Schr\"odinger equation with random
data on $\mathbf{R}^{d}$, $\mathbf{T}^{d}$ and the unit ball
$\Theta=\{x\in\mathbf{R}^{3}:|x|<1\}$, respectively.

\subsection{Motivation}
Bhimani and Choudhary \cite{BC2026} established \eqref{1.09} and
\eqref{1.010}. A natural question is whether the randomization of
single functions and the full randomization
technique introduced in Hadama and Yamamoto \cite{HY} and applied by
Yan et al. \cite{YDHXY2024} can be used to improve these results in the
probabilistic sense.

\subsection{Main content}
Now we present the main content as follows.
Firstly,
for $f\in H^{s}(\R^{d}\times\T^{m})$ with $s>\frac{d+m}{d+m+2}$, we perform  a suitable decomposition on $f$:
\begin{eqnarray*}
&&f(x,y)=\sum_{k\in\SZ^{m}}\int_{\SR^{d}}e^{ix\cdot\xi}e^{iy\cdot k}\mathscr{F}_{xy}f(\xi,k)d\xi\nonumber\\
&&=\sum_{|k|\leq N}\int_{|\xi|\leq N}e^{ix\cdot\xi}e^{iy\cdot k}\mathscr{F}_{xy}f(\xi,k)d\xi\nonumber\\
&&\qquad+\sum_{|k|\geq N+1}\int_{\SR^{d}}e^{ix\cdot\xi}e^{iy\cdot k}\mathscr{F}_{xy}f(\xi,k)d\xi\nonumber\\
&&\qquad+\sum_{|k|\leq N}\int_{|\xi|\geq N+1}e^{ix\cdot\xi}e^{iy\cdot k}\mathscr{F}_{xy}f(\xi,k)d\xi\nonumber\\
&&=K_{1}+K_{2}+K_{3},
\end{eqnarray*}
where
\begin{eqnarray*}
&&K_{1}=\sum_{|k|\leq N}\int_{|\xi|\leq N}e^{ix\cdot\xi}e^{iy\cdot k}\mathscr{F}_{xy}f(\xi,k)d\xi,\\
&&K_{2}=\sum_{|k|\geq N+1}\int_{\SR^{d}}e^{ix\cdot\xi}e^{iy\cdot k}\mathscr{F}_{xy}f(\xi,k)d\xi,\\
&&K_{3}=\sum_{|k|\leq N}\int_{|\xi|\geq N+1}e^{ix\cdot\xi}e^{iy\cdot k}\mathscr{F}_{xy}f(\xi,k)d\xi,
\end{eqnarray*}
then, based on the above decomposition,
we present an alternative proof of Corollary 1.2 of  Bhimani and Choudhary \cite{BC2026}. Secondly,
 when $f\in L^{2}(\mathbf{R}^{d}\times\mathbf{T}^{m}),$
 we establish the probabilistic convergence
 related to the
  Schr\"odinger operator on the waveguide manifolds, thus, we
improve the result of Corollary 1.2 of  Bhimani and Choudhary \cite{BC2026} in the probabilistic sense.
When
\begin{eqnarray*}
&\|\gamma_{0}\|_{\mathfrak{S}^{2}}:=\left(\sum\limits_{n=1}^{\infty}
|a_{n}|^{2}\right)^{\frac{1}{2}}<\infty,
\end{eqnarray*}
 where $(a_{n}^{2})_{n}$ denote the the eigenvalues of the operator $\gamma_{0}^{\ast}\gamma_{0}$,
     we establish the probabilistic convergence
 of density function  of  randomized operator  associated with
 the  Schr\"odinger operator
on $\mathbf{R}^{d}\times\mathbf{T}^{m}$. Thus, our result improves Corollary 1.10 of
Bhimani and Choudhary \cite{BC2026} in the probabilistic sense.
The key ingredients are the randomization of
single function and the full randomization of compact operators.

\subsection{Introduction to notations and spaces}
In this subsection, we introduce some notations and function spaces
that will be used throughout the proofs.  For two quantities $a,b$, we write $a \sim b$ if there exist constants $C_1,C_2>0$ such that
$C_1 |a| \leq |b| \leq C_2 |a|$.  $(x,y)\in\R^{d}\times\T^{m}$,
 $(\xi,k)\in\R^{d}\times\Z^{m}$. We define $B^{d}(0,1):=\{\xi\in\R^{d}:|\xi|\leq 1\}$,
 $\langle(\xi,k)\rangle:=(1+|\xi|^{2}+|k|^{2})^{\frac{1}{2}}$ and
\begin{eqnarray*}
&&\mathscr{F}_{x}f(\xi):=\frac{1}{(2\pi)^{\frac{d}{2}}}\int_{\SR^{d}}e^{-ix\cdot\xi}f(x)dx,\\
&&\mathscr{F}_{x}^{-1}f(x):=\frac{1}{(2\pi)^{\frac{d}{2}}}\int_{\SR^{d}}e^{ix\cdot\xi}\mathscr{F}_{x}f(\xi)d\xi,\\
&&\mathscr{F}_{y}f(k):=\frac{1}{(2\pi)^{\frac{m}{2}}}\int_{\ST^{m}}e^{-iy\cdot k}f(y)dy,\\
&&\mathscr{F}_{y}^{-1}f(y):=\frac{1}{(2\pi)^{\frac{m}{2}}}\sum_{k=(k_{1},\ldots,k_{m})\in\SZ^{m}}e^{iy \cdot k}\mathscr{F}_{y}f(k),\\
&&\mathscr{F}_{xy}f(\xi,k):=\frac{1}{(2\pi)^{\frac{d+m}{2}}}\int_{\SR^{d}\times\ST^{m}}e^{-iy\cdot k}e^{-ix\cdot\xi}f(x,y)dxdy,\\
&&\mathscr{F}_{xy}^{-1}f(x,y):=\frac{1}{(2\pi)^{\frac{d+m}{2}}}\sum_{k=(k_{1},\ldots,k_{m})\in\SZ^{m}}e^{iy \cdot k}
\int_{\SR^{d}}e^{ix\cdot\xi}\mathscr{F}_{xy}f(\xi,k)d\xi,\\
&&e^{it\Delta}f(x,y):=\frac{1}{(2\pi)^{\frac{d+m}{2}}}\sum_{k=(k_{1},\ldots,k_{m})\in\SZ^{m}}e^{iy \cdot k}
\int_{\SR^{d}}e^{ix\cdot\xi}e^{-it(|\xi|^{2}+|k|^{2})}\mathscr{F}_{xy}f(\xi,k)d\xi,\\
&&\|f\|_{H_{x\in\mathbf{R}^{d} y\in \mathbf{T}^{m}}^{s}}
=\left\|\left\|\langle(\xi,k)\rangle^{s}\mathscr{F}_{xy}f(\xi,k)\right\|_{\ell_{k}^{2}}\right\|_{L_{\xi}^{2}}
=\left(\int_{\SR^{d}}\sum\limits_{k\in \SZ^{m}}|\langle(\xi,k)\rangle^{s}\mathscr{F}_{xy}f(\xi,k)|^{2}d\xi\right)^{\frac{1}{2}},\\
&&\|f(\xi,k)\|_{L_{\xi}^{2}\ell_{k}^{2}}=\left\|\left\|f(\xi,k)\right\|_{\ell_{k}^{2}}\right\|_{L_{\xi}^{2}}
=\left(\int_{\SR^{d}}\sum\limits_{k\in \SZ^{m}}|f(\xi,k)|^{2}d\xi\right)^{\frac{1}{2}}.
\end{eqnarray*}
For each $1\leq\beta<\infty$, the Schatten class $\mathfrak{S}^{\beta}$
is defined as the space of all compact operators whose $\mathfrak{S}^{\beta}$ norm
\begin{eqnarray*}
&\|\gamma\|_{\mathfrak{S}^{\beta}}:=\left(\sum\limits_{j=1}^{\infty}
|\lambda_{j}|^{\beta}\right)^{\frac{1}{\beta}}
\end{eqnarray*}
is finite, where $(\lambda_{j}^{2})(j\in \mathbf{N}^{+})$ denote the the eigenvalues of the operator $\gamma^{\ast}\gamma$.

This family includes two important special cases:
the Hilbert-Schmidt norm $(\beta=2)$, which for an integral operator
agrees with the $L^{2}$ norm of its kernel, and the  operator norm
$(\beta=\infty)$, defined by
$\|\gamma\|_{\mathfrak{S}^{\infty}}=\|\gamma\|_{L^{2}\longrightarrow L^{2}}$.

\subsection{Initial value randomization}
In this section, we introduce the randomization of a single function
and the full randomization of compact operators.

\noindent{\bf Randomization of single function on $\R^{d}\times\T^{m}$.}
The randomization of a single function on
$\R$ was originally introduced in
\cite{BOP-2015, BOP2015, ZF2011, ZF2012}.
Let $\psi(\xi)\in C_{c}^{\infty}(\R^{d})$ be an even function with
 $\supp\psi(\xi)\subset\{\xi\in\R^{d}:|\xi|\leq 1\}$ and $0\leq \psi\leq 1$, such that
\begin{eqnarray*}
&&\sum_{l\in\SZ^{d}}\psi(\xi-l)=1.
\end{eqnarray*}
For each $l\in\Z^{d}$, define the Fourier multiplier operator $\psi(D-l)$ by
\begin{eqnarray*}
&&\psi(D-l)f(x)=\mathscr{F}_{\xi}^{-1}(\psi(\xi-l)\mathscr{F}_{x}f(\xi)).
\end{eqnarray*}
Let $\left(\Omega,\mathcal{A}, \mathbb{P}\right)=
\left(\prod\limits_{j=1}^{d}\Omega_{j},\prod\limits_{j=1}^{d}\mathcal{A}_{j},
\prod\limits_{j=1}^{d}\mathbb{P}_{j}\right)$,
$\left(\tilde{\Omega},\tilde{\mathcal{A}}, \tilde{\mathbb{P}}\right)
=\left(\prod\limits_{i=1}^{m}\tilde{\Omega}_{i},\prod\limits_{i=1}^{m}
\tilde{\mathcal{A}}_{i}, \prod\limits_{i=1}^{m}\tilde{\mathbb{P}}_{i}\right)$, and
$(\overline{\Omega},\overline{\mathcal{A}}, \overline{\mathbb{P}})$
be three probability spaces. $\omega=(\omega_{1},\ldots,\omega_{d})\in \Omega$,
 $\tilde{\omega}=(\tilde{\omega}_{1},\ldots,\tilde{\omega}_{m})\in \tilde{\Omega},   \overline{\omega}\in \overline{\Omega}$.
Let
$\{g_{l_{j}}^{(1)}(\omega_{j})\}_{l_{j}\in\mathbf{Z}}$,
$\{g_{k_{i}}^{(2)}(\tilde{\omega}_{i})\}_{k_{i}\in\mathbf{Z}}$,
and $\{g_{n}^{(3)}(\overline{\omega})\}_{n\in\mathbf{N}^{+}}$
be three sequences of independent, zero-mean, real-valued random variables
with probability distributions
$\mu_{l_{j}}^{(1)}$, $\mu_{k_{i}}^{(2)}$, and $\mu_{n}^{(3)}$, respectively.
Assume that these distributions satisfy the following property:
for all $l_{j}\in\mathbf{Z}$, $k_{i}\in\mathbf{Z}$, $n\in\mathbf{N}^{+}$
 and $\gamma_{l_{j}},\gamma_{k_{i}}, \gamma_{n}\in\mathbf{R}$,
there exist  $c_{1},c_{2},c_{3}>0$ such that
\begin{eqnarray}
&&\Big|\int_{-\infty}^{+\infty}e^{\gamma_{l_{j}} x_{j}}d\mu_{l_{j}}^{(1)}(x_{j})\Big|\leq
 e^{c_{1}\gamma_{l_{j}}^2},\label{1.011}\\
&&\Big|\int_{-\infty}^{+\infty}e^{\gamma_{k_{i}} x_{i}}d\mu_{k_{i}}^{(2)}(x_{i})\Big|\leq
 e^{c_{2}\gamma_{k_{i}}^2},\label{1.012}\\
&&\Big|\int_{-\infty}^{+\infty}e^{\gamma_{n} x}d\mu_{n}^{(3)}(x)\Big|\leq
 e^{c_{3}\gamma_{n}^2}.\label{1.013}
\end{eqnarray}
Let $f\in L^{2}(\R^{d}\times\T^{m})$. We define its randomization as follows:
\begin{eqnarray}
&&f^{\omega,\tilde{\omega}}=\sum_{k\in\SZ^{m}}
\left(\prod_{i=1}^{m}g_{k_{i}}^{(2)}(\tilde{\omega}_{i})\right)
\sum_{l\in\SZ^{d}}\left(\prod_{j=1}^{d}g_{l_{j}}^{(1)}(\omega_{j})\right)
\psi(D-l)\mathscr{F}_{y}f(x,k)e^{ik\cdot y}.\label{1.014}
\end{eqnarray}

\noindent{\bf Full randomization of compact operator on $\R^{d}\times\T^{m}$.}
The full randomization of a compact operator on $\mathbf{R}$
was introduced in Hadama and Yamamoto \cite{HY}.
Let $\gamma_{0}$ be a compact operator on $L^{2}(\mathbf{R}^{d}\times\mathbf{T}^{m})$
admitting the singular-value decomposition
\begin{eqnarray}
&&\gamma_{0}=\sum_{n=1}^{\infty}a_{n}|f_{n}\rangle\langle f_{n}|,\label{1.015}
\end{eqnarray}
where $a_{n}\in\mathbb{C}$ and $(f_{n})_{n=1}^{\infty}$ is an orthonormal sequence
 in $L^{2}(\mathbf{R}^{d}\times\mathbf{T}^{m})$.

For any $(\omega, \widetilde{\omega}, \overline{\omega})\in \Omega\times \widetilde{\Omega}\times\overline{\Omega}$,
the full randomization of $\gamma_{0}$
is defined by
\begin{eqnarray}
&&\gamma_{0}^{\omega,\widetilde{\omega},\overline{\omega}}=\sum\limits_{n=1}^{\infty}a_{n}g_{n}^{(3)}
(\overline{\omega})|f_{n}^{\omega,\tilde{\omega}}\rangle\langle f_{n}^{\omega,\tilde{\omega}}|,\label{1.016}
\end{eqnarray}
where  $f_{n}^{\omega,\widetilde{\omega}}$ denotes the randomization of $f_{n}$
defined in \eqref{1.014}.

By using  $|u\rangle\langle v| f=\langle v,f\rangle u$ and
the definition of density function of $\gamma_{0}$, we deduce from \eqref{1.016} that
\begin{eqnarray}
&\hspace{-1cm}\rho_{\gamma_{0}^{\omega, \tilde{\omega},\overline{\omega}}}=
\sum\limits_{n=1}^{\infty} a_n g_{n}^{(3)}(\overline{\omega})
\left|f_{n}^{\omega,\tilde{\omega}}\right|^2,\, \rho_{e^{it\Delta} \gamma_{0}^{\omega, \tilde{\omega},\overline{\omega}}
e^{-it\Delta}}=\sum\limits_{n=1}^{\infty} a_{n} g_{n}^{(3)}(\overline{\omega})
\left|e^{it\Delta}f_{n}^{\omega,\tilde{\omega}}\right|^{2}.\label{1.017}
\end{eqnarray}

\subsection{The main results}

\begin{Theorem}\label{Theorem1}
Let $d,m\ge 1$ and $f\in H^{s}(\mathbf{R}^{d}\times\mathbf{T}^{m})$ with
$s>\frac{d+m}{d+m+2}$. Then
\begin{eqnarray}
&&\lim_{t\rightarrow0}e^{it\Delta}f(x,y)=f(x,y)
\quad\text{for a.e.\ }(x,y)\in\mathbf{R}^{d}\times\mathbf{T}^{m}.
\label{1.018}
\end{eqnarray}

\end{Theorem}

\begin{Remark}
Theorem 1.1  is an alternative  proof of Corollary 1.2 of  Bhimani and Choudhary \cite{BC2026}.

\end{Remark}

\begin{Theorem}\label{Theorem2}
Assume that $d,m\geq1$, $f\in L^{2}(\R^{d}\times\T^{m})$ and denote
 by $f^{\omega,\tilde{\omega}}$ its randomization as defined in \eqref{1.014}.
 Then, for $\alpha>0$, we have
\begin{eqnarray}
&&\lim_{t\rightarrow0}(\mathbb{P}\times\tilde{\mathbb{P}})
\left(\left\{(\omega,\tilde{\omega})\in\Omega\times\tilde{\Omega}:
\left|e^{it\Delta}f^{\omega,\tilde{\omega}}-f^{\omega,\tilde{\omega}}
\right|>\alpha\right\}\right)=0,\label{1.019}
\end{eqnarray}
uniformly in  $(x,y)$. In addition, for any $\epsilon>0$ and $\alpha\geq 2Ce\epsilon^{2}\left(\ln\left(\frac{C_{1}}{\epsilon}\right)\right)^{\frac{d+m}{2}}$,
if $|t|<\frac{\epsilon^{2}}{M_{1}^{2}\|f\|_{L_{xy}^{2}}}$ then
\begin{eqnarray}
&&(\mathbb{P}\times\tilde{\mathbb{P}})
\left(\left\{(\omega,\tilde{\omega})\in\Omega\times\tilde{\Omega}:
\left|e^{it\Delta}f^{\omega,\tilde{\omega}}-f^{\omega,\tilde{\omega}}
\right|>\alpha\right\}\right)\leq \epsilon,\label{1.020}
\end{eqnarray}
where $M_{1}$ appears in \eqref{3.06}.
\end{Theorem}

\begin{Theorem}\label{Theorem3}
Suppose that $d,m\geq1$, $p \in [2, \infty)$  and let
 $(f_{n})_{n=1}^{\infty}$ be an orthonormal sequence in $L^{2}(\mathbf{R}^{d}\times\mathbf{T}^{m})$.
Then for every $\epsilon>0$, there exists $0<\delta<\epsilon^{2}/M_{2}^{2}$ such that,
whenever $|t|<\delta$,
\begin{eqnarray}
&&\left\|\rho_{e^{it\Delta} \gamma_{0}^{\omega, \tilde{\omega},\overline{\omega}}
e^{-it\Delta}}-\rho_{\gamma_{0}^{\omega, \tilde{\omega},\overline{\omega}}}\right\|_{L_{\omega\widetilde{\omega}\overline{\omega}}^{p}
(\Omega\times\widetilde{\Omega}\times\overline{\Omega})}
\leq Cp^{\frac{2(d+m)+1}{2}}\epsilon^{2}(\|\gamma_{0}\|_{\mathfrak{S}^{2}}+1),\label{1.021}
\end{eqnarray}
where $\gamma_{0} \in \mathfrak{S}^{2}(L^{2}(\R^{d}\times\T^{m}))$ and   is compact and self-adjoint, $M_{2}$ is
 the constant appearing in \eqref{3.020} and
\begin{eqnarray*}
&&\rho_{e^{it\Delta} \gamma_{0}^{\omega, \tilde{\omega},\overline{\omega}}
e^{-it\Delta}}-\rho_{\gamma_{0}^{\omega, \tilde{\omega},\overline{\omega}}}=\sum\limits_{n=1}^{\infty} a_{n} g_{n}^{(3)}(\overline{\omega})\left(
|e^{it\Delta}f_{n}^{\omega,\tilde{\omega}}|^{2}-|f_{n}^{\omega,\tilde{\omega}}|^{2}\right).
\end{eqnarray*}
Here $f_{n}^{\omega,\widetilde{\omega}}$ is defined as in \eqref{1.014}.
Moreover, we have
\begin{eqnarray}
&&\lim\limits_{t \rightarrow 0}(\mathbb{P}\times \tilde{\mathbb{P}}\times\overline{\mathbb{P}})
\left(\left\{(\omega ,\tilde{\omega}, \overline{\omega}) \in(\Omega \times
\tilde{\Omega}\times\overline{\Omega}): \left|\rho_{e^{it\Delta} \gamma_{0}^{\omega, \tilde{\omega},\overline{\omega}}
e^{-it\Delta}}-\rho_{\gamma_{0}^{\omega, \tilde{\omega},\overline{\omega}}}\right|>C\alpha_{1}\right\}\right)\nonumber\\
&&=0,\label{1.022}
\end{eqnarray}
where
\begin{eqnarray*}
&&\alpha_{1}=C(\|\gamma_{0}\|_{\mathfrak{S}^{2}}+1)e\epsilon^{2}
\left(\ln\frac{1}{\epsilon}\right)^{\frac{2(d+m)+1}{2}}.
\end{eqnarray*}

\end{Theorem}

\bigskip

\section{Preliminaries}

\setcounter{equation}{0}

\setcounter{Theorem}{0}

\setcounter{Lemma}{0}

\setcounter{Proposition}{0}

\setcounter{Corollary}{0}

\setcounter{section}{2}
This section is devoted to the following lemmas, which will be needed in the subsequent proofs.

\begin{Lemma}\label{lem2.1}
Let $d,m\geq1$, $f\in L^{2}(\R^{d}\times \mathbf{T}^{m})$, $\supp \psi\subset\{\xi\in\R^{d}:|\xi|\leq 1\}$. Then, we have
\begin{eqnarray}
&&\sum_{l\in\SZ^{d}}\left\|\psi(\xi-l)\mathscr{F}_{xy}f(\xi,k)\right\|_{L_{\xi}^{2}\ell_{k}^{2}}^{2}
\sim\|f\|_{L_{xy}^{2}(\SR^{d}\times\ST^{m})}^{2}.\label{2.01}
\end{eqnarray}

\end{Lemma}

\noindent{\bf Proof.}
Note that
\begin{eqnarray}
&&\mathscr{F}_{xy}f(\xi,k)=\sum_{l\in\SZ^{d}}\psi(\xi-l)\mathscr{F}_{xy}f(\xi,k).\label{2.02}
\end{eqnarray}
It follows from \eqref{2.02}, Plancherel identity and $\supp \psi\subset\{\xi\in\R^{d}:|\xi|\leq 1\}$, $0\leq \psi\leq 1$ that
\begin{eqnarray}
&&\|f\|_{L_{xy}^{2}(\SR^{d}\times\ST^{m})}^{2}=\|\mathscr{F}_{xy}f(\xi,k)\|_{L_{\xi}^{2}\ell_{k}^{2}}^{2}
=\left\|\sum_{l\in\SZ^{d}}\psi(\xi-l)\mathscr{F}_{xy}f(\xi,k)\right\|_{L_{\xi}^{2}\ell_{k}^{2}}^{2}\nonumber\\
&&=\int_{\SR^{d}}\sum_{k\in\SZ^{m}}\left|\sum_{l\in\SZ^{d}}\psi(\xi-l)\mathscr{F}_{xy}f(\xi,k)\right|^{2}d\xi\nonumber\\
&&=\sum_{k\in\SZ^{m}}\int_{\SR^{d}}\left|\sum_{l\in\SZ^{d}}\psi(\xi-l)\mathscr{F}_{xy}f(\xi,k)\right|^{2}d\xi\nonumber\\
&&=\sum_{k\in\SZ^{m}}\sum_{l\in\SZ^{d}}\sum_{|l-l_{1}|\leq 2}\int_{\SR^{d}}\psi(\xi-l)\psi(\xi-l_{1})|\mathscr{F}_{xy}f(\xi,k))|^{2}
d\xi\nonumber\\
&&\geq \sum_{k\in\SZ^{m}}\sum_{l\in\SZ^{d}}\int_{\SR^{d}}|\psi(\xi-l)\mathscr{F}_{xy}f(\xi,k)|^{2}d\xi\nonumber\\
&&=\sum_{l\in\SZ^{d}}\int_{\SR^{d}}\sum_{k\in\SZ^{m}}|\psi(\xi-l)\mathscr{F}_{xy}f(\xi,k)|^{2}d\xi\nonumber\\
&&=\sum_{l\in\SZ^{d}}\left\|\psi(\xi-l)\mathscr{F}_{xy}f(\xi,k)\right\|_{L_{\xi}^{2}\ell_{k}^{2}}^{2}.\label{2.03}
\end{eqnarray}
Moreover, by using Cauchy-Schwarz inequality, we have
\begin{eqnarray}
&&\|f\|_{L_{xy}^{2}(\SR^{d}\times\ST^{m})}^{2}=\sum_{k\in\SZ^{m}}\sum_{l\in\SZ^{d}}
\sum_{\substack{l_{1}\in\SZ^{d},\\|l-l_{1}|\leq2}}\int_{\SR^{d}}\psi(\xi-l)\psi(\xi-l_{1})\mathscr{F}_{xy}f(\xi,k)\overline{\mathscr{F}_{xy}f(\xi,k)}d\xi\nonumber\\
&&\leq \frac{1}{2}
\sum_{k\in\SZ^{m}}\sum_{l\in\SZ^{d}}\sum_{\substack{l_{1}\in\SZ^{d},\\|l-l_{1}|\leq2}}
\int_{\SR^{d}}(\psi^{2}(\xi-l)+\psi^{2}(\xi-l_{1}))|\mathscr{F}_{xy}f(\xi,k)|^{2}d\xi\nonumber\\
&&\leq C
\sum_{k\in\SZ^{m}}\sum_{l\in\SZ^{d}}\int_{\SR^{d}}|\psi(\xi-l)\mathscr{F}_{xy}f(\xi,k)|^{2}d\xi\nonumber\\
&&\quad+C
\sum_{k\in\SZ^{m}}\sum_{l_{1}\in\SZ^{d}}\int_{\SR^{d}}|\psi(\xi-l_{1})\mathscr{F}_{xy}f(\xi,k)|^{2}d\xi\nonumber\\
&&=C
\sum_{l\in\SZ^{d}}\int_{\SR^{d}}\sum_{k\in\SZ^{m}}|\psi(\xi-l)\mathscr{F}_{xy}f(\xi,k)|^{2}d\xi\nonumber\\
&&\quad+C
\sum_{l_{1}\in\SZ^{d}}\int_{\SR^{d}}\sum_{k\in\SZ^{m}}|\psi(\xi-l_{1})\mathscr{F}_{xy}f(\xi,k)|^{2}d\xi\nonumber\\
&&= C\sum_{l\in\SZ^{d}}\left\|\psi(\xi-l)\mathscr{F}_{xy}f(\xi,k)\right\|_{L_{\xi}^{2}\ell_{k}^{2}}^{2}
+C\sum_{l_{1}\in\SZ^{d}}\left\|\psi(\xi-l_{1})\mathscr{F}_{xy}f(\xi,k)\right\|_{L_{\xi}^{2}\ell_{k}^{2}}^{2}\nonumber\\
&&= 2C\sum_{l\in\SZ^{d}}\left\|\psi(\xi-l)\mathscr{F}_{xy}f(\xi,k)\right\|_{L_{\xi}^{2}\ell_{k}^{2}}^{2}.\label{2.04}
\end{eqnarray}
Combining \eqref{2.03} with \eqref{2.04}, we conclude that \eqref{2.01} holds.

The proof of Lemma \ref{lem2.1} is completed.

\begin{Lemma}\label{lem2.2}
Let $d,m\geq1$ and $f\in L^{2}(\R^{d}\times \mathbf{T}^{m})$. Then, we have
\begin{eqnarray}
&&\left(\sum_{k\in \SZ^{m}}\sum_{l\in\SZ^{d}}\left|\psi(D-l)\mathscr{F}_{y}f(x,k)\right|^{2}\right)^{\frac{1}{2}}\leq C\|f\|_{L_{xy}^{2}(\SR^{d}\times\ST^{m})}.\label{2.05}
\end{eqnarray}

\end{Lemma}

\noindent{\bf Proof.}
By using Lemma \ref{lem2.1}, in order to prove \eqref{2.05}, it suffices to prove that
\begin{eqnarray}
&&\sum_{k\in \SZ^{m}}\sum_{l\in\SZ^{d}}|\psi(D-l)\mathscr{F}_{y}f(x,k)|^{2}
\leq C\sum_{l\in\SZ^{d}}\|\psi(\xi-l)\mathscr{F}_{xy}f(\xi,k)\|_{L_{\xi}^{2}\ell_{k}^{2}}^{2}.\label{2.06}
\end{eqnarray}
Now, we prove \eqref{2.06}. By using the Cauchy-Schwarz inequality and $\supp \psi\subset\{\xi\in\R^{d}:|\xi|\leq 1\}$, we have
\begin{eqnarray}
&&\sum_{k\in \SZ^{m}}\sum_{l\in\SZ^{d}}|\psi(D-l)\mathscr{F}_{y}f(x,k)|^{2}=\frac{1}{(2\pi)^{\frac{d}{2}}}\sum_{k\in\SZ^{m}}\sum_{l\in\SZ^{d}}
\left|\int_{\SR^{d}}e^{ix\cdot\xi}\psi(\xi-l)\mathscr{F}_{xy}f(\xi,k)d\xi\right|^{2}\nonumber\\
&&=\frac{1}{(2\pi)^{\frac{d}{2}}}\sum_{k\in\SZ^{m}}\sum_{l\in\SZ^{d}}
\left|\int_{|\xi-l|\leq 1}e^{ix\cdot\xi}\psi(\xi-l)\mathscr{F}_{xy}f(\xi,k)d\xi\right|^{2}\nonumber\\
&&\leq \frac{1}{(2\pi)^{\frac{d}{2}}}\sum_{k\in\SZ^{m}}\sum_{l\in\SZ^{d}}
\left(\int_{|\xi-l|\leq 1}|\psi(\xi-l)\mathscr{F}_{xy}f(\xi,k)|^{2}d\xi\int_{|\xi-l|\leq 1}d\xi\right)\nonumber\\
&&=\frac{1}{(2\pi)^{\frac{d}{2}}}\frac{\pi^{d/2}}{\Gamma(\frac{d}{2}+1)}\sum_{k\in\SZ^{m}}\sum_{l\in\SZ^{d}}\int_{|\xi-l|\leq 1}|\psi(\xi-l)\mathscr{F}_{xy}f(\xi,k)|^{2}d\xi\nonumber\\
&&=\frac{1}{2^{\frac{d}{2}}\Gamma(\frac{d}{2}+1)}\sum_{k\in\SZ^{m}}\sum_{l\in\SZ^{d}}\|\psi(\xi-l)\mathscr{F}_{xy}f(\xi,k)\|_{L_{\xi}^{2}}^{2}\nonumber\\
&&=\frac{1}{2^{\frac{d}{2}}\Gamma(\frac{d}{2}+1)}\sum_{l\in\SZ^{d}}\|\psi(\xi-l)\mathscr{F}_{xy}f(\xi,k)\|_{L_{\xi}^{2}\ell_{k}^{2}}^{2}.\label{2.07}
\end{eqnarray}
It follows from \eqref{2.07}  that \eqref{2.06} is valid.

The proof of Lemma \ref{lem2.2} is completed.

\begin{Lemma}\label{lem2.3}
Let $d,m\geq1$ and $f\in L^{2}(\R^{d}\times \mathbf{T}^{m})$. Then, we have
\begin{eqnarray}
&&\left(\sum_{k\in \SZ^{m}}\sum_{l\in\SZ^{d}}|\psi(D-l)e^{it\Delta}(\mathscr{F}_{y}f(x,k)e^{ik\cdot y})|^{2}\right)^{\frac{1}{2}}
\leq C\|f\|_{L_{xy}^{2}(\SR^{d}\times\ST^{m})}.\label{2.08}
\end{eqnarray}

\end{Lemma}

\noindent{\bf Proof.}
By using Lemma \ref{lem2.1}, in order to prove \eqref{2.08}, it suffices to show that
\begin{eqnarray}
&&\sum_{k\in \SZ^{m}}\sum_{l\in\SZ^{d}}|\psi(D-l)e^{it\Delta}(\mathscr{F}_{y}f(x,k)e^{iy\cdot k})|^{2}\nonumber\\
&&\leq C\sum_{l\in\SZ^{d}}\|\psi(\xi-l)\mathscr{F}_{xy}f(\xi,k)\|_{L_{\xi}^{2}\ell_{k}^{2}}^{2}.\label{2.09}
\end{eqnarray}
Now, we prove \eqref{2.09}. It follows from the Cauchy-Schwarz inequality and $\supp \psi\subset\{\xi\in\R^{d}:|\xi|\leq 1\}$ that
\begin{eqnarray}
&&\sum_{k\in \SZ^{m}}\sum_{l\in\SZ^{d}}|\psi(D-l)e^{it\Delta}(\mathscr{F}_{y}f(x,k)e^{iy\cdot k})|^{2}\nonumber\\
&&=\frac{1}{(2\pi)^{\frac{d+m}{2}}}\sum_{k\in\SZ^{m}}\sum_{l\in\SZ^{d}}
\left|\sum_{l_{1}\in\SZ^{d}}\int_{\SR^{d}}e^{ix\cdot\xi}e^{il_{1}\cdot y}e^{-it(|\xi|^{2}+|l_{1}|^{2})}
\psi(\xi-l)\mathscr{F}_{xy}f(\xi,k)\right.\nonumber\\
&&\qquad\left.\times\frac{1}{(2\pi)^{\frac{m}{2}}}\int_{\ST^{m}}e^{-il_{1}\cdot y}e^{ik\cdot y}dyd\xi\right|^{2}\nonumber\\
&&=\frac{1}{(2\pi)^{\frac{d+m}{2}}}\sum_{k\in\SZ^{m}}\sum_{l\in\SZ^{d}}
\left|\int_{\SR^{d}}e^{ix\cdot\xi}e^{ik\cdot y}e^{-it(|\xi|^{2}+|k|^{2})}\psi(\xi-l)\mathscr{F}_{xy}f(\xi,k)d\xi\right|^{2}\nonumber\\
&&=\frac{1}{(2\pi)^{\frac{d+m}{2}}}\sum_{k\in\SZ^{m}}\sum_{l\in\SZ^{d}}
\left|\int_{|\xi-l|\leq 1}e^{ix\cdot\xi}e^{ik\cdot y}e^{-it(|\xi|^{2}+|k|^{2})}\psi(\xi-l)\mathscr{F}_{xy}f(\xi,k)d\xi\right|^{2}\nonumber\\
&&\leq \frac{1}{(2\pi)^{\frac{d+m}{2}}}\sum_{k\in\SZ^{m}}\sum_{l\in\SZ^{d}}
\left(\int_{|\xi-l|\leq 1}|\psi(\xi-l)\mathscr{F}_{xy}f(\xi,k)|^{2}d\xi\int_{|\xi-l|\leq 1}d\xi\right)\nonumber\\
&&= \frac{1}{(2\pi)^{\frac{d+m}{2}}}\frac{\pi^{d/2}}{\Gamma(\frac{d}{2}+1)}\sum_{k\in\SZ^{m}}\sum_{l\in\SZ^{d}}\int_{|\xi-l|\leq 1}|\psi(\xi-l)\mathscr{F}_{xy}f(\xi,k)|^{2}d\xi\nonumber\\
&&=\frac{1}{2^{\frac{d}{2}}(2\pi)^{\frac{m}{2}}\Gamma(\frac{d}{2}+1)}\sum_{k\in\SZ^{m}}
\sum_{l\in\SZ^{d}}\|\psi(\xi-l)\mathscr{F}_{xy}f(\xi,k)\|_{L_{\xi}^{2}}^{2}\nonumber\\
&&=\frac{1}{2^{\frac{d}{2}}(2\pi)^{\frac{m}{2}}\Gamma(\frac{d}{2}+1)}
\sum_{l\in\SZ^{d}}\|\psi(\xi-l)\mathscr{F}_{xy}f(\xi,k)\|_{L_{\xi}^{2}\ell_{k}^{2}}^{2},\label{2.010}
\end{eqnarray}
By using \eqref{2.010}, we have that \eqref{2.09} is valid.

The proof of Lemma \ref{lem2.3} is completed.

\begin{Lemma}\label{lem2.4}
Let $d,m\geq1$ and $f\in H^{s}(\R^{d}\times \mathbf{T}^{m})$. Then, for all $\epsilon>0$, there exist $N\in \N^{+}$ such that
\begin{eqnarray}
&&\sum_{|k|\geq N+1}\int_{\SR^{d}}\langle(\xi,k)\rangle^{2s}|\mathscr{F}_{xy}f(\xi,k)|^{2}d\xi\leq \frac{\epsilon^{2}}{4},\label{2.011}\\
&&\sum_{|k|\leq N}\int_{|\xi|\geq N+1}\langle(\xi,k)\rangle^{2s}|\mathscr{F}_{xy}f(\xi,k)|^{2}d\xi\leq \frac{3\epsilon^{2}}{8}.\label{2.012}
\end{eqnarray}

\end{Lemma}

\noindent{\bf Proof.}
It follows from $f\in H^{s}(\R^{d}\times \mathbf{T}^{m})$ that
\begin{eqnarray}
&&\sum_{k\in \SZ^{m}}\int_{\SR^{d}}\langle(\xi,k)\rangle^{2s}|\mathscr{F}_{xy}f(\xi,k)|^{2}d\xi<\infty.\label{2.013}
\end{eqnarray}
From \eqref{2.013}, for all $\epsilon>0$, there exists $N_{1}\in\N^{+}$ such that
\begin{eqnarray}
&&\sum_{|k|\geq N_{1}+1}\int_{\SR^{d}}\langle(\xi,k)\rangle^{2s}|\mathscr{F}_{xy}f(\xi,k)|^{2}d\xi\leq \frac{\epsilon^{2}}{4}.\label{2.014}
\end{eqnarray}
Moreover, for above $N_{1}$ and any $\epsilon>0$, there exists
$N_{2}\in\mathbf{N}^{+}$ such that
\begin{eqnarray}
&&\sum_{|k|\leq N_{1}}\int_{|\xi|\geq N_{2}+1}\langle(\xi,k)\rangle^{2s}|\mathscr{F}_{xy}f(\xi,k)|^{2}d\xi\leq \frac{\epsilon^{2}}{8}.\label{2.015}
\end{eqnarray}
We define $N:={\rm max}\left\{N_{1},N_{2}\right\}.$
We claim that (\ref{2.011})-(\ref{2.012}) are valid.

\noindent (1) When $N_{1}=N_{2}$, we take $N=N_{1}$. By using \eqref{2.014} and \eqref{2.015}, we derive
\begin{eqnarray}
&&\sum_{|k|\geq N+1}\int_{\SR^{d}}\langle(\xi,k)\rangle^{2s}|\mathscr{F}_{xy}f(\xi,k)|^{2}d\xi
\leq \frac{\epsilon^{2}}{4},\label{2.016}\\
&&\sum_{|k|\leq N}\int_{|\xi|\geq N+1}\langle(\xi,k)\rangle^{2s}|\mathscr{F}_{xy}f(\xi,k)|^{2}d\xi\leq \frac{\epsilon^{2}}{8}.\label{2.017}
\end{eqnarray}
\noindent (2)
When $N_{1}>N_{2}$, we take $N=N_{1}$. It follows from \eqref{2.014} that
\begin{eqnarray}
&&\sum_{|k|\geq N+1}\int_{\SR^{d}}\langle(\xi,k)\rangle^{2s}|\mathscr{F}_{xy}f(\xi,k)|^{2}d\xi\nonumber\\
&&=\sum_{|k|\geq N_{1}+1}\int_{\SR^{d}}\langle(\xi,k)\rangle^{2s}|\mathscr{F}_{xy}f(\xi,k)|^{2}d\xi
\leq \frac{\epsilon^{2}}{4}.\label{2.018}
\end{eqnarray}
By using \eqref{2.015}, we have
\begin{eqnarray}
&&\sum_{|k|\leq N}\int_{|\xi|\geq N+1}\langle(\xi,k)\rangle^{2s}|\mathscr{F}_{xy}f(\xi,k)|^{2}d\xi=
\sum_{|k|\leq N_{1}}\int_{|\xi|\geq N_{1}+1}\langle(\xi,k)\rangle^{2s}|\mathscr{F}_{xy}f(\xi,k)|^{2}d\xi\nonumber\\
&&\leq \sum_{|k|\leq N_{1}}\int_{|\xi|\geq N_{2}+1}\langle(\xi,k)\rangle^{2s}|\mathscr{F}_{xy}f(\xi,k)|^{2}d\xi
\leq \frac{\epsilon^{2}}{8}.\label{2.019}
\end{eqnarray}
\noindent (3)
When $N_{1}<N_{2}$, we take $N=N_{2}$. It follows from \eqref{2.014} that
\begin{eqnarray}
&&\sum_{|k|\geq N+1}\int_{\SR^{d}}\langle(\xi,k)\rangle^{2s}|\mathscr{F}_{xy}f(\xi,k)|^{2}d\xi\nonumber\\
&&=\sum_{|k|\geq N_{2}+1}\int_{\SR^{d}}\langle(\xi,k)\rangle^{2s}|\mathscr{F}_{xy}f(\xi,k)|^{2}d\xi\nonumber\\
&&\leq \sum_{|k|\geq N_{1}+1}\int_{\SR^{d}}\langle(\xi,k)\rangle^{2s}|\mathscr{F}_{xy}f(\xi,k)|^{2}d\xi
\leq \frac{\epsilon^{2}}{4}.\label{2.020}
\end{eqnarray}
By using \eqref{2.014} and \eqref{2.015}, we obtain
\begin{eqnarray}
&&\sum_{|k|\leq N}\int_{|\xi|\geq N+1}\langle(\xi,k)\rangle^{2s}|\mathscr{F}_{xy}f(\xi,k)|^{2}d\xi=
\sum_{|k|\leq N_{2}}\int_{|\xi|\geq N_{2}+1}\langle(\xi,k)\rangle^{2s}|\mathscr{F}_{xy}f(\xi,k)|^{2}d\xi\nonumber\\
&&= \sum_{N_{1}+1\leq|k|\leq N_{2}}\int_{|\xi|\geq N_{2}+1}\langle(\xi,k)\rangle^{2s}|\mathscr{F}_{xy}f(\xi,k)|^{2}d\xi+\sum_{|k|\leq N_{1}}\int_{|\xi|\geq N_{2}+1}\langle(\xi,k)\rangle^{2s}|\mathscr{F}_{xy}f(\xi,k)|^{2}d\xi\nonumber\\
&&\leq \sum_{|k|\geq N_{1}+1}\int_{\SR^{d}}\langle(\xi,k)\rangle^{2s}|\mathscr{F}_{xy}f(\xi,k)|^{2}d\xi+\sum_{|k|\leq N_{1}}\int_{|\xi|\geq N_{2}+1}\langle(\xi,k)\rangle^{2s}|\mathscr{F}_{xy}f(\xi,k)|^{2}d\xi\nonumber\\
&&\leq \frac{3\epsilon^{2}}{8}.\label{2.021}
\end{eqnarray}

The proof of Lemma \ref{lem2.4} is completed.

\begin{Lemma}\label{lem2.5}
Let $d,m\geq1$, $p\geq1$ and $f\in H^{s}(\R^{d}\times \mathbf{T}^{m})$ with $s>\frac{d+m}{d+m+2}$. Then, we have
\begin{eqnarray}
&&\left\|\sup_{0<t\leq 1}|e^{it\Delta}f|\right\|_{L_{x}^{p}(B^{d}(0,1)\times\ST^{m})}\leq C\|f\|_{H^{s}(\SR^{d}\times\ST^{m})}.\label{2.022}
\end{eqnarray}

\end{Lemma}

The proof of Lemma \ref{lem2.5} can be found in \cite[Theorem1.1 and Lemma 3.1]{BC2026}.

\bigskip

\section{Probabilistic estimates}

\setcounter{equation}{0}

 \setcounter{Theorem}{0}

\setcounter{Lemma}{0}

\setcounter{Proposition}{0}

\setcounter{section}{3}

This section provides several Khintchine-type inequalities and probabilistic estimates, which will be used in the subsequent proofs.

\begin{Lemma}\label{lem3.1}
Suppose that
$\{g_{l_{j}}^{(1)}(\omega_{j})\}_{l_{j}\in\mathbf{Z}}$,
$\{g_{k_{i}}^{(2)}(\tilde{\omega}_{i})\}_{k_{i}\in\mathbf{Z}}$,
and $\{g_{n}^{(3)}(\overline{\omega})\}_{n\in\mathbf{N}^{+}}$
are three sequences of independent, zero-mean, real-valued random variables with probability distributions
$\mu_{l_{j}}^{(1)}$, $\mu_{k_{i}}^{(2)}$, and $\mu_{n}^{(3)}$, respectively,  which satisfy \eqref{1.011}, \eqref{1.012}, and \eqref{1.013}, respectively.  Let $a_{k_{i}},c_{l_{j}}\in \ell^{2}(\Z)$, $b_{n}\in \ell^{2}(\mathbf{N}^{+})$ and $p\geq2$. Then, we have
\begin{eqnarray}
&&\left\|\sum_{l_{j}\in\SZ}g_{l_{j}}^{(1)}(\omega_{j})c_{l_{j}}\right\|_{L_{\omega_{j}}^{p}(\Omega_{j})}\leq C\sqrt{p}\|c_{l_{j}}\|_{\ell_{l_{j}}^{2}(\SZ)},\label{3.01}\\
&&\left\|\sum_{k_{i}\in\SZ}g_{k_{i}}^{(2)}(\tilde{\omega}_{i})a_{k_{i}}\right\|_{L_{\tilde{\omega}_{i}}^{p}(\tilde{\Omega}_{i})}\leq C\sqrt{p}\|a_{k_{i}}\|_{\ell_{k_{i}}^{2}(\SZ)},\label{3.02}\\
&&\left\|\sum_{n\in\SN}g_{n}^{(3)}(\overline{\omega})b_{n}\right\|_{L_{\overline{\omega}}^{p}(\overline{\Omega})}\leq C\sqrt{p}\|b_{n}\|_{\ell_{n}^{2}(\SN^{+})}.\label{3.03}
\end{eqnarray}
\end{Lemma}

The proofs of \eqref{3.01}, \eqref{3.02} and \eqref{3.03} can be found in \cite[Lemma 3.1]{BT2008}.

\begin{Lemma}\label{lem3.2}
Let $d,m\geq1$ and $f\in L^{2}(\R^{d}\times\T^{m})$. Then, for any $\epsilon, \alpha>0$, there exist $C, C_{1}>0$ such that
\begin{eqnarray}
&&(\mathbb{P}\times\tilde{\mathbb{P}})(\Omega_{1}^{c})\leq C_{1}e^{-\left(\frac{\alpha}{Ce\left(\epsilon^{2}+|t|M_{1}^{2}\|f\|_{L_{xy}^{2}}\right)}\right)^{\frac{2}{d+m}}},\label{3.04}
\end{eqnarray}
where $M_{1}$ will appear in \eqref{3.06} and $\Omega_{1}^{c}=\{(\omega,\tilde{\omega})\in\Omega\times\tilde{\Omega}:|e^{it\Delta}f^{\omega,\tilde{\omega}}-f^{\omega,\tilde{\omega}}|>\alpha\}$.
Here $f^{\omega,\tilde{\omega}}$ is defined as in \eqref{1.014}.
\end{Lemma}
\noindent{\bf Proof.}
By using Lemmas \ref{lem2.2} and \ref{lem3.1}, and $p\geq2$, we have
\begin{eqnarray}
&&\|e^{it\Delta}f^{\omega,\tilde{\omega}}-f^{\omega,\tilde{\omega}}\|_{L_{\omega\tilde{\omega}}^{p}}\nonumber\\
&&=\left\|\sum_{k=(k_{1},\ldots, k_{m})\in\SZ^{m}}\left(\prod_{i=1}^{m}g_{k_{i}}^{(2)}(\tilde{\omega}_{i})\right)
\sum_{l=(l_{1},\ldots,l_{d})\in\SZ^{d}}\left(\prod_{j=1}^{d}g_{l_{j}}^{(1)}(\omega_{j})\right)\right.\nonumber\\
&&\times\left.\psi(D-l)\left[e^{it\Delta}\left(\mathscr{F}_{y}f(x,k)e^{iy\cdot k}\right)
-\mathscr{F}_{y}f(x,k)e^{iy\cdot k}\right]
\right\|_{L_{\omega}^{p}L_{\tilde{\omega}}^{p}}\nonumber\\
&&\leq Cp^{\frac{d+m}{2}}\left(\sum_{k\in\SZ^{m}}\sum_{l\in\SZ^{d}}\left|\int_{\SR^{d}}e^{ix\cdot\xi}e^{iy\cdot k}\psi(\xi-l)
\left(e^{-it(|\xi|^{2}+|k|^{2})}-1\right)\mathscr{F}_{xy}f(\xi,k)d\xi\right|^{2}\right)^{\frac{1}{2}}\nonumber\\
&&= Cp^{\frac{d+m}{2}}S^{\frac{1}{2}},\label{3.05}
\end{eqnarray}
where
\begin{eqnarray*}
&&S=\sum_{k\in\SZ^{m}}\sum_{l\in\SZ^{d}}\left|\int_{\SR^{d}}e^{ix\cdot\xi}e^{iy\cdot k}\psi(\xi-l)
\left(e^{-it(|\xi|^{2}+|k|^{2})}-1\right)\mathscr{F}_{xy}f(\xi,k)d\xi\right|^{2}.
\end{eqnarray*}
For all $\epsilon>0$, we claim that
\begin{eqnarray}
&&S^{\frac{1}{2}}\leq C(\epsilon^{2}+|t|M_{1}^{2}\|f\|_{L_{xy}^{2}}),\label{3.06}
\end{eqnarray}
where $M_1$ depends on $M$.

\noindent It follows from Lemma \ref{lem2.1} that
\begin{eqnarray}
&&\sum_{l\in\SZ^{d}}\left\|\psi(\xi-l)\mathscr{F}_{xy}f(\xi,k)\right\|_{L_{\xi}^{2}\ell_{k}^{2}}^{2}
=\sum_{l\in\SZ^{d}}\sum_{k\in\SZ^{m}}\int_{\SR^{d}}|\psi(\xi-l)\mathscr{F}_{xy}f(\xi,k)|^{2}d\xi\nonumber\\
&&=\sum_{k\in\SZ^{m}}\sum_{l\in\SZ^{d}}\int_{\SR^{d}}|\psi(\xi-l)\mathscr{F}_{xy}f(\xi,k)|^{2}d\xi
\sim\|f\|_{L_{xy}^{2}(\SR^{d}\times\ST^{m})}^{2}.\label{3.07}
\end{eqnarray}
From \eqref{3.07}, for all $\epsilon>0$, there exists $M_{1}\in \mathbf{N}^{+}$ such that
\begin{eqnarray}
&&\left(\sum\limits_{|k|\geq M_{1}+1}
\sum_{l\in\SZ^{d}}\left\|\psi(\xi-l)\mathscr{F}_{xy}f(\xi,k)\right\|_{L_{\xi}^{2}}^{2}\right)^{\frac{1}{2}}\leq
\frac{\epsilon^{2}}{2\left(\frac{\pi^{d/2}}{\Gamma(\frac{d}{2}+1)}\right)^{1/2}},\label{3.08}\\
&&\left(\sum\limits_{|k|\leq M_{1}}
\sum_{|l|\geq M_{1}+1}\left\|\psi(\xi-l)\mathscr{F}_{xy}f(\xi,k)\right\|_{L_{\xi}^{2}}^{2}\right)^{\frac{1}{2}}\leq
\frac{\epsilon^{2}}{2\left(\frac{\pi^{d/2}}{\Gamma(\frac{d}{2}+1)}\right)^{1/2}}.\label{3.09}
\end{eqnarray}
Note that $\supp\psi\subset\{\xi\in\R^{d}:|\xi|\leq 1\}$ and
$\left|e^{-it(|\xi|^{2}+|k|^{2})}-1\right|\leq 2$. It follows from \eqref{3.08} and Cauchy-Schwarz inequality that
\begin{eqnarray}
&&\left(\sum\limits_{|k| \geq M_1+1}\sum_{l\in\SZ^{d}}\left|\int_{\SR^{d}} \psi(\xi-l)\left(e^{-it(|\xi|^{2}+|k|^{2})}-1\right)
 e^{ix\cdot\xi}e^{iy\cdot k}\mathscr{F}_{xy}f(\xi,k)d\xi\right|^2\right)^{\frac{1}{2}}\nonumber\\
&&\leq 2\left(\sum\limits_{|k| \geq M_1+1} \sum_{l\in\SZ^{d}}\int_{\SR^{d}}\left|\psi(\xi-l)
\mathscr{F}_{xy}f(\xi,k)\right|^2 d\xi\left(\int_{|\xi-l|\leq 1}d\xi\right)\right)^{\frac{1}{2}}\nonumber\\
&&=2\left(\frac{\pi^{d/2}}{\Gamma(\frac{d}{2}+1)}\right)^{1/2}\left(\sum\limits_{|k| \geq M_{1}+1}\sum_{l\in\SZ^{d}}\left\|\psi(\xi-l)
\mathscr{F}_{xy}f(\xi,k)\right\|_{L_{\xi}^2}^2\right)^{\frac{1}{2}}\leq \epsilon^{2}.\label{3.010}
\end{eqnarray}
Note that $\supp\psi\subset\{\xi\in\R^{d}:|\xi|\leq 1\}$ and
$\left|e^{-it(|\xi|^{2}+|k|^{2})}-1\right|\leq 2$. It follows from \eqref{3.09} and Cauchy-Schwarz inequality that
\begin{eqnarray}
&&\left(\sum\limits_{|k| \leq M_1}\sum_{|l|\geq M_{1}+1}\left|\int_{\SR^{d}} \psi(\xi-l)\left(e^{-it(|\xi|^{2}+|k|^{2})}-1\right)
 e^{ix\cdot\xi}e^{iy\cdot k}\mathscr{F}_{xy}f(\xi,k)d\xi\right|^2\right)^{\frac{1}{2}}\nonumber\\
&&\leq 2\left(\sum\limits_{|k| \leq M_1} \sum_{|l|\geq M_{1}+1}\int_{\SR^{d}}\left|\psi(\xi-l)
\mathscr{F}_{xy}f(\xi,k)\right|^2 d\xi\left(\int_{|\xi-l|\leq1}d\xi\right)\right)^{\frac{1}{2}}\nonumber\\
&&=2\left(\frac{\pi^{d/2}}{\Gamma(\frac{d}{2}+1)}\right)^{1/2}\left(\sum\limits_{|k| \leq M_{1}}\sum_{|l|\geq M_{1}+1}\left\|\psi(\xi-l)
\mathscr{F}_{xy}f(\xi,k)\right\|_{L_{\xi}^2}^2\right)^{\frac{1}{2}}\leq \epsilon^{2}.\label{3.011}
\end{eqnarray}
Note that $\supp\psi\subset\{\xi\in\R^{d}: |\xi|\leq 1\}$ and
$\left|e^{-it(|\xi|^{2}+|k|^{2})}-1\right|\leq C|t|(|\xi|^{2}+|k|^{2})$.
It follows from Lemma \ref{lem2.1} and Cauchy-Schwarz inequality that
\begin{eqnarray}
&&\left(\sum\limits_{|k| \leq M_1}\sum_{|l|\leq M_{1}}\left|\int_{\SR^{d}} \psi(\xi-l)\left(e^{-it(|\xi|^{2}+|k|^{2})}-1\right)
 e^{ix\cdot\xi}e^{iy\cdot k}\mathscr{F}_{xy}f(\xi,k)d\xi\right|^2\right)^{\frac{1}{2}}\nonumber\\
&&\leq C|t|\left(\sum\limits_{|k| \leq M_1} \sum_{|l|\leq M_{1}}\int_{\SR^{d}}(|\xi|^{2}+|k|^{2})^{2}\left|\psi(\xi-l)
\mathscr{F}_{xy}f(\xi,k)\right|^2 d\xi\right)^{\frac{1}{2}}\nonumber\\
&&\leq C|t|((M_{1}+1)^{2}+M_{1}^{2})\left(\sum\limits_{|k| \leq M_{1}}\sum_{|l|\leq M_{1}}\left\|\psi(\xi-l)
\mathscr{F}_{xy}f(\xi,k)\right\|_{L_{\xi}^2}^2\right)^{\frac{1}{2}}\nonumber\\
&&\leq C|t|M_{1}^{2}
\left(\sum\limits_{k\in\SZ^{m}}\sum_{l\in\SZ^{d}}\left\|\psi(\xi-l)
\mathscr{F}_{xy}f(\xi,k)\right\|_{L_{\xi}^2}^2\right)^{\frac{1}{2}}\nonumber\\
&&\leq C|t|M_{1}^{2}\|f\|_{L_{xy}^{2}(\SR^{d}\times\ST^{m})}.\label{3.012}
\end{eqnarray}
Combining \eqref{3.010} and \eqref{3.011} with \eqref{3.012}, we conclude that \eqref{3.06} holds.

\noindent It follows from \eqref{3.05}, \eqref{3.06} and Chebyshev inequality that
\begin{eqnarray}
&&(\mathbb{P}\times\tilde{\mathbb{P}})(\Omega_{1}^{c})\leq
\int_{\Omega_{1}^{c}}\frac{|e^{it\Delta}f^{\omega,\tilde{\omega}}-f^{\omega,\tilde{\omega}}|^{p}}{\alpha^{p}}
d\mathbb{P}(\omega)d\tilde{\mathbb{P}}(\tilde{\omega})\nonumber\\
&&\leq \frac{\|e^{it\Delta}f^{\omega,\tilde{\omega}}-f^{\omega,\tilde{\omega}}\|_{L_{\omega\tilde{\omega}}^{p}}^{p}}{\alpha^{p}}\leq \left(\frac{Cp^{\frac{d+m}{2}}(\epsilon^{2}+|t|M_{1}^{2}\|f\|_{L_{xy}^{2}})}{\alpha}\right)^{p}\label{3.013}
\end{eqnarray}
 for all $\epsilon, \alpha>0$.
We choose
\begin{eqnarray*}
&&p=\left(\frac{\alpha}{Ce(\epsilon^{2}+|t|M_{1}^{2}\|f\|_{L_{xy}^{2}})}\right)^{\frac{2}{d+m}}.
\end{eqnarray*}
Then, we have
\begin{eqnarray*}
&&\left(\frac{Cp^{\frac{d+m}{2}}(\epsilon^{2}+|t|M_{1}^{2}\|f\|_{L_{xy}^{2}})}{\alpha}\right)^{p}=e^{-p}
=e^{-\left(\frac{\alpha}{Ce\left(\epsilon^{2}+|t|M_{1}^{2}\|f\|_{L_{xy}^{2}}\right)}\right)^{\frac{2}{d+m}}}.
\end{eqnarray*}
When $p\geq2$, we have
\begin{eqnarray}
&&(\mathbb{P}\times\tilde{\mathbb{P}})(\Omega_{1}^{c})\leq e^{-p}=e^{-\left(\frac{\alpha}{Ce\left(\epsilon^{2}+|t|M_{1}^{2}\|f\|_{L_{xy}^{2}}\right)}\right)^{\frac{2}{d+m}}}.\label{3.014}
\end{eqnarray}
When $p\leq2$, we have
\begin{eqnarray}
&&(\mathbb{P}\times\tilde{\mathbb{P}})(\Omega_{1}^{c})\leq 1=e^{-2}e^{2}\leq C_{1}
e^{-\left(\frac{\alpha}{Ce\left(\epsilon^{2}+|t|M_{1}^{2}\|f\|_{L_{xy}^{2}}\right)}\right)^{\frac{2}{d+m}}}.\label{3.015}
\end{eqnarray}
Combining \eqref{3.014} and \eqref{3.015}, we conclude that \eqref{3.04} holds.

The proof of Lemma \ref{lem3.2} is completed.

\begin{Lemma}\label{lem3.3}
Let $p\geq2$, $d,m\geq1$, $\{a_{n}\}_{n=1}^{\infty}\in\ell_{n}^{2}$, $\{f_{n}\}_{n=1}^{\infty}$ is an orthonormal system such that $\|f_{n}\|_{L_{xy}^{2}(\SR^{d}\times\ST^{m})}=1$.
Then for all $\epsilon>0$, $\exists\delta>0$, whenever $|t|<\delta<\frac{\epsilon^{2}}{M_{2}^{2}}$, we have
\begin{eqnarray}
&&\left\|a_{n}\left\|e^{it\Delta}f_{n}^{\omega,\tilde{\omega}}-f_{n}^{\omega,\tilde{\omega}}
\right\|_{L_{\omega\tilde{\omega}}^{p}(\Omega\times\tilde{\Omega})}\right\|_{\ell_{n}^{2}}
\leq Cp^{\frac{d+m}{2}}\epsilon^{2}(\|\gamma_{0}\|_{\mathfrak{S}^{2}}+1),\label{3.016}
\end{eqnarray}
where $M_{2}$ will appear in \eqref{3.020} and $f_{n}^{\omega,\tilde{\omega}}$ is defined as in \eqref{1.014},
\begin{eqnarray*}
&&\|\gamma_{0}\|_{\mathfrak{S}^{2}}=\left(\sum_{n=1}^{\infty}|a_{n}|^{2}\right)^{\frac{1}{2}}.
\end{eqnarray*}
\end{Lemma}

\noindent{\bf Proof.}
It follows from Lemma \ref{lem3.1} that
\begin{eqnarray}
&&\left\|a_{n}\left\|e^{it\Delta}f_{n}^{\omega,\tilde{\omega}}-f_{n}^{\omega,\tilde{\omega}}
\right\|_{L_{\omega\tilde{\omega}}^{p}(\Omega\times\tilde{\Omega})}\right\|_{\ell_{n}^{2}}\nonumber\\
&&\leq Cp^{\frac{d+m}{2}}\left(\sum_{n=1}^{\infty}|a_{n}|^{2}\sum_{k\in\SZ^{m}}\sum_{l\in\SZ^{d}}\left|\int_{\SR^{d}}
e^{ix\cdot\xi}e^{iy\cdot k}\psi(\xi-l)
\left(e^{-it(|\xi|^{2}+|k|^{2})}-1\right)\mathscr{F}_{xy}f_{n}(\xi,k)d\xi\right|^{2}\right)^{\frac{1}{2}}\nonumber\\
&&=Cp^{\frac{d+m}{2}}\left(\sum_{n=1}^{\infty}|a_{n}|^{2}S_{n}\right)^{\frac{1}{2}},\label{3.017}
\end{eqnarray}
where
\begin{eqnarray*}
&&S_{n}=\sum_{k\in\SZ^{m}}\sum_{l\in\SZ^{d}}\left|\int_{\SR^{d}}e^{ix\cdot\xi}e^{iy\cdot k}\psi(\xi-l)
\left(e^{-it(|\xi|^{2}+|k|^{2})}-1\right)\mathscr{F}_{xy}f_{n}(\xi,k)d\xi\right|^{2}.
\end{eqnarray*}
By using $\{a_{n}\}\in\ell_{n}^{2}$, we have that for all $\epsilon>0$, there exists $M\in\N^{+}$ such that
\begin{eqnarray}
&&\left(\sum_{n=M+1}^{\infty}|a_{n}|^{2}\right)^{\frac{1}{2}}\leq \epsilon^{2}.\label{3.018}
\end{eqnarray}
It follows from \eqref{3.018}, H\"older inequality, Lemma \ref{lem2.1} and $\|f_{n}\|_{L^{2}}=1$ that
\begin{eqnarray}
&&\left(\sum_{n=M+1}^{\infty}|a_{n}|^{2}S_{n}\right)^{\frac{1}{2}}
\leq C\left(\sum_{n=M+1}^{\infty}|a_{n}|^{2}\sum_{k\in\SZ^{m}}\sum_{l\in\SZ^{d}}\int_{\SR^{d}}|\psi(\xi-l)
\mathscr{F}_{xy}f_{n}(\xi,k)|^{2}d\xi\right)^{\frac{1}{2}}\nonumber\\
&&=C\left(\sum_{n=M+1}^{\infty}|a_{n}|^{2}\sum_{l\in\SZ^{d}}\|\psi(\xi-l)
\mathscr{F}_{xy}f_{n}(\xi,k)\|_{L_{\xi}^{2}\ell_{k}^{2}}^{2}\right)^{\frac{1}{2}}\nonumber\\
&&\leq C\left(\sum_{n=M+1}^{\infty}|a_{n}|^{2}\|f_{n}\|_{L_{xy}^{2}(\SR^{d}\times\ST^{m})}^{2}\right)^{\frac{1}{2}}\nonumber\\
&&\leq C\left(\sum_{n=M+1}^{\infty}|a_{n}|^{2}\right)^{\frac{1}{2}}\leq C\epsilon^{2}.\label{3.019}
\end{eqnarray}
For $1\leq n\leq M$ and all $\epsilon>0$, by using a proof similar to \eqref{3.06}, we have
\begin{eqnarray}
&&S_{n}^{\frac{1}{2}}\leq C(\epsilon^{2}+|t|M_{2}^{2}),\label{3.020}
\end{eqnarray}
where $M_2$ depends on $M$.

\noindent  By using  \eqref{3.017}, \eqref{3.019} and \eqref{3.020},  for $\forall\epsilon>0$,   $\exists \delta$ satisfying $0<\delta<\frac{\epsilon^{2}}{M_{2}^{2}}$,
when $|t|<\delta<\frac{\epsilon^{2}}{M_{2}^{2}}$, we have
\begin{eqnarray}
&&\left\|a_{n}\left\|e^{it\Delta}f_{n}^{\omega,\tilde{\omega}}-f_{n}^{\omega,\tilde{\omega}}
\right\|_{L_{\omega\tilde{\omega}}^{p}(\Omega\times\tilde{\Omega})}
\right\|_{\ell_{n}^{2}}
\leq C p^{\frac{d+m}{2}}\left(\sum_{n=1}^{+\infty}\left|a_{n}\right|^{2} S_{n}\right)^{\frac{1}{2}}\nonumber\\
&&\leq C p^{\frac{d+m}{2}}\left(\sum_{n=1}^M\left|a_{n}\right|^{2}S_{n}\right)^{\frac{1}{2}}
+C p^{\frac{d+m}{2}}\left(\sum_{n=M+1}^{+\infty}\left|a_{n}\right|^{2} S_{n}\right)^{\frac{1}{2}}\nonumber\\
&&\leq C p^{\frac{d+m}{2}}(|t|M_{2}^{2}+\epsilon^{2})
\left(\sum_{n=1}^{M} |a_{n}|^2\right)^{\frac{1}{2}}+C p^{\frac{d+m}{2}}\epsilon^{2}\nonumber\\
&&\leq C p^{\frac{d+m}{2}}\left(\epsilon^{2}\left(\sum_{n=1}^{\infty} |a_n|^2\right)^{\frac{1}{2}}+\epsilon^{2}\right)
\leq C p^{\frac{d+m}{2}}\epsilon^{2}\left(\left\|\gamma_0\right\|_{\mathfrak{S}^2}+1\right).
\label{3.021}
\end{eqnarray}

The proof of Lemma \ref{lem3.3} is completed.

\begin{Lemma}\label{lem3.4}
Let $F(t,\omega,\tilde{\omega}, \overline{\omega})$ be a real-valued measurable function
on $[-1,1]\times\Omega\times\tilde{\Omega}\times\overline{\Omega}$, and let $p\ge 2$.
Suppose that for every $\epsilon>0$, when $|t|<\frac{\epsilon^{2}}{M_{2}^{2}},$ the following estimate holds:
\begin{eqnarray*}
&&A(t)=\|F(t)\|_{L_{\omega\tilde{\omega}\overline{\omega}}^{p}(\Omega\times\tilde{\Omega}\times\overline{\Omega})}\leq Cp^{\frac{2(d+m)+1}{2}}\epsilon^{2}(
\|\gamma_{0}\|_{\mathfrak{S}^{2}}+1),
\end{eqnarray*}
where $M_{2}$ will appear in \eqref{3.020}.
Then, we have
\begin{eqnarray*}
&&\lim_{t\rightarrow0}(\mathbb{P}\times\tilde{\mathbb{P}}\times\overline{\mathbb{P}})(\Omega_{2}^{c})=0,
\end{eqnarray*}
where
\begin{eqnarray*}
&&\Omega_{2}^{c}=\left\{(\omega,\tilde{\omega}, \overline{\omega})\in\Omega\times\tilde{\Omega}\times\overline{\Omega}: |F|>
C(\|\gamma_{0}\|_{\mathfrak{S}^{2}}+1)e\epsilon^{2}\left(\ln\frac{1}{\epsilon}\right)^{\frac{2(d+m)+1}{2}}\right\}.
\end{eqnarray*}
\end{Lemma}

By a proof similar to \cite[Lemma 6.7]{YDHXY2024}, we obtain Lemma \ref{lem3.4}.

\begin{Lemma}\label{lem3.5}
Let $d,m\geq1$ and $f\in L^{2}(\R^{d}\times\T^{m})$, $\|f\|_{L_{xy}^{2}}=1$. Then, for $p\geq2$, we have
\begin{eqnarray}
&&\|f^{\omega,\tilde{\omega}}\|_{L_{\omega\tilde{\omega}}^{p}}\leq  Cp^{\frac{d+m}{2}},\label{3.022}
\end{eqnarray}
where $f^{\omega,\tilde{\omega}}$ is defined as in \eqref{1.014}.
\end{Lemma}
\noindent{\bf Proof.}
By using Lemmas \ref{lem2.2} and \ref{lem3.1}, and $p\geq2$, we have
\begin{eqnarray}
&&\|f^{\omega,\tilde{\omega}}\|_{L_{\omega\tilde{\omega}}^{p}}
=\left\|\sum_{k\in\SZ^{m}}\left(\prod_{i=1}^{m}g_{k_{i}}^{(2)}(\tilde{\omega}_{i})\right)\sum_{l\in\SZ^{d}}
\left(\prod_{j=1}^{d}g_{l_{j}}^{(1)}(\omega_{j})\right)\psi(D-l)\mathscr{F}_{y}f(x,k)e^{iy\cdot k}
\right\|_{L_{\omega}^{p}L_{\tilde{\omega}}^{p}}\nonumber\\
&&\leq Cp^{\frac{m}{2}}\left\|\sum_{l\in\SZ^{d}}\left(\prod_{j=1}^{d}g_{l_{j}}^{(1)}(\omega_{j})\right)\psi(D-l)
\mathscr{F}_{y}f(x,k)\right\|_{L_{\omega}^{p}\ell_{k}^{2}}\nonumber\\
&&\leq Cp^{\frac{m}{2}}\left\|\sum_{l\in\SZ^{d}}\left(\prod_{j=1}^{d}g_{l_{j}}^{(1)}(\omega_{j})\right)
\psi(D-l)\mathscr{F}_{y}f(x,k)\right\|_{\ell_{k}^{2}L_{\omega}^{p}}\nonumber\\
&&\leq Cp^{\frac{d+m}{2}}\left\|\psi(D-l)\mathscr{F}_{y}f(x,k)\right\|_{\ell_{l}^{2}\ell_{k}^{2}}\nonumber\\
&&\leq Cp^{\frac{d+m}{2}}\|f\|_{L^{2}(\SR^{d}\times\ST^{m})}=Cp^{\frac{d+m}{2}}.\label{3.023}
\end{eqnarray}
It follows from \eqref{3.023} that \eqref{3.022} is valid.

The proof of Lemma \ref{lem3.5} is completed.

\begin{Lemma}\label{lem3.6}
Let $d,m\geq1$  and $f\in L^{2}(\R^{d}\times\T^{m})$, $\|f\|_{L_{xy}^{2}}=1$. Then, for $p\geq2$, we have
\begin{eqnarray}
&&\left\|e^{it\Delta}f^{\omega,\tilde{\omega}}\right\|_{L_{\omega\tilde{\omega}}^{p}}\leq Cp^{\frac{d+m}{2}},\label{3.024}
\end{eqnarray}
where $f^{\omega,\tilde{\omega}}$ is defined as in \eqref{1.014}.
\end{Lemma}
\noindent{\bf Proof.}
By using Lemmas \ref{lem2.3} and \ref{lem3.1}, and $p\geq2$, we have
\begin{eqnarray}
&&\left\|e^{it\Delta}f^{\omega,\tilde{\omega}}\right\|_{L_{\omega\tilde{\omega}}^{p}}\nonumber\\
&&=\left\|\sum_{k\in\SZ^{m}}\left(\prod_{i=1}^{m}g_{k_{i}}^{(2)}(\tilde{\omega}_{i})\right)\sum_{l\in\SZ^{d}}
\left(\prod_{j=1}^{d}g_{l_{j}}^{(1)}(\omega_{j})\right)\psi(D-l)e^{it\Delta}(\mathscr{F}_{y}f(x,k)e^{iy\cdot k})
\right\|_{L_{\omega}^{p}L_{\tilde{\omega}}^{p}}\nonumber\\
&&\leq Cp^{\frac{m}{2}}\left\|\sum_{l\in\SZ^{d}}\left(\prod_{j=1}^{d}g_{l_{j}}^{(1)}(\omega_{j})\right)\psi(D-l)
e^{it\Delta}(\mathscr{F}_{y}f(x,k)e^{iy\cdot k})\right\|_{L_{\omega}^{p}\ell_{k}^{2}}\nonumber\\
&&\leq Cp^{\frac{m}{2}}\left\|\sum_{l\in\SZ^{d}}\left(\prod_{j=1}^{d}g_{l_{j}}^{(1)}(\omega_{j})\right)
\psi(D-l)e^{it\Delta}(\mathscr{F}_{y}f(x,k)e^{iy\cdot k})\right\|_{\ell_{k}^{2}L_{\omega}^{p}}\nonumber\\
&&\leq Cp^{\frac{d+m}{2}}\left\|\psi(D-l)e^{it\Delta}(\mathscr{F}_{y}f(x,k)e^{iy\cdot k})\right\|_{\ell_{l}^{2}\ell_{k}^{2}}\nonumber\\
&&\leq Cp^{\frac{d+m}{2}}\|f\|_{L^{2}(\SR^{d}\times\ST^{m})}= Cp^{\frac{d+m}{2}}
.\label{3.025}
\end{eqnarray}
It follows from \eqref{3.025} that \eqref{3.024} is valid.

The proof of Lemma \ref{lem3.6} is completed.

\bigskip
\bigskip

\section{Proof of Theorem  1.1}

\setcounter{equation}{0}

 \setcounter{Theorem}{0}

\setcounter{Lemma}{0}

\setcounter{Proposition}{0}

\setcounter{section}{4}
In this section, we prove Theorem \ref{Theorem1}.

\noindent{\bf Proof of Theorem \ref{Theorem1}.} For $f\in H^{s}(\R^{d}\times\T^{m})$ with $s>\frac{d+m}{d+m+2}$, we have
\begin{eqnarray}
&&f(x,y)=\sum_{k\in\SZ^{m}}\int_{\SR^{d}}e^{ix\cdot\xi}e^{iy\cdot k}\mathscr{F}_{xy}f(\xi,k)d\xi\nonumber\\
&&=\sum_{|k|\leq N}\int_{|\xi|\leq N}e^{ix\cdot\xi}e^{iy\cdot k}\mathscr{F}_{xy}f(\xi,k)d\xi\nonumber\\
&&\qquad+\sum_{|k|\geq N+1}\int_{\SR^{d}}e^{ix\cdot\xi}e^{iy\cdot k}\mathscr{F}_{xy}f(\xi,k)d\xi\nonumber\\
&&\qquad+\sum_{|k|\leq N}\int_{|\xi|\geq N+1}e^{ix\cdot\xi}e^{iy\cdot k}\mathscr{F}_{xy}f(\xi,k)d\xi\nonumber\\
&&=K_{1}+K_{2}+K_{3},\label{4.01}
\end{eqnarray}
where
\begin{eqnarray*}
&&K_{1}=\sum_{|k|\leq N}\int_{|\xi|\leq N}e^{ix\cdot\xi}e^{iy\cdot k}\mathscr{F}_{xy}f(\xi,k)d\xi,\\
&&K_{2}=\sum_{|k|\geq N+1}\int_{\SR^{d}}e^{ix\cdot\xi}e^{iy\cdot k}\mathscr{F}_{xy}f(\xi,k)d\xi,\\
&&K_{3}=\sum_{|k|\leq N}\int_{|\xi|\geq N+1}e^{ix\cdot\xi}e^{iy\cdot k}\mathscr{F}_{xy}f(\xi,k)d\xi.
\end{eqnarray*}
By using \eqref{4.01}, we have
\begin{eqnarray}
\lim_{t\rightarrow0}(e^{it\Delta}f-f)=
\lim_{t\rightarrow0}(e^{it\Delta}K_{1}-K_{1})+\lim_{t\rightarrow0}
(e^{it\Delta}K_{2}-K_{2})+\lim_{t\rightarrow0}(e^{it\Delta}K_{3}-K_{3}).\label{4.02}
\end{eqnarray}
We claim that
\begin{eqnarray}
&&\lim_{t\rightarrow0}(e^{it\Delta}K_{1}-K_{1})=0,\label{4.03}\\
&&\lim_{t\rightarrow0}(e^{it\Delta}K_{2}-K_{2})=0,\label{4.04}\\
&&\lim_{t\rightarrow0}(e^{it\Delta}K_{3}-K_{3})=0.\label{4.05}
\end{eqnarray}
It follows from H\"older inequality and $|e^{-it(|\xi|^{2}+|k|^{2})}-1|\leq C|t|(|\xi|^{2}+|k|^{2})$ that
\begin{eqnarray}
&&\left|e^{it\Delta}K_{1}-K_{1}\right|
=\left|\sum_{|k|\leq N}\int_{|\xi|\leq N}e^{ix\cdot\xi}e^{iy\cdot k}\left(e^{-it(|\xi|^{2}+|k|^{2})}-1\right)\mathscr{F}_{xy}f(\xi,k)d\xi\right|\nonumber\\
&&\leq \sum_{|k|\leq N}\int_{|\xi|\leq N}\left|e^{ix\cdot\xi}e^{iy\cdot k}\left(e^{-it(|\xi|^{2}+|k|^{2})}-1\right)\right||\mathscr{F}_{xy}f(\xi,k)|d\xi\nonumber\\
&&\leq 2C|t|N^{2}\sum_{|k|\leq N}\int_{|\xi|\leq N}|\mathscr{F}_{xy}f(\xi,k)|d\xi\nonumber\\
&&\leq 2C|t|N^{2}\sum_{|k|\leq N}\left(\int_{|\xi|\leq N}|\mathscr{F}_{xy}f(\xi,k)|^{2}d\xi\right)^{\frac{1}{2}}\left(\int_{|\xi|\leq N}d\xi\right)^{\frac{1}{2}}\nonumber\\
&&=2C|t|N^{2}\left(\frac{\pi^{\frac{d}{2}}}{\Gamma(\frac{d}{2}+1)}N^{d}\right)^{\frac{1}{2}}\sum_{|k|\leq N}\left(\int_{|\xi|\leq N}|\mathscr{F}_{xy}f(\xi,k)|^{2}d\xi\right)^{\frac{1}{2}}\nonumber\\
&&\leq 2C|t|N^{2}\left(\frac{\pi^{\frac{d}{2}}}{\Gamma(\frac{d}{2}+1)}N^{d}\right)^{\frac{1}{2}}\left(\sum_{|k|\leq N}\int_{|\xi|\leq N}|\mathscr{F}_{xy}f(\xi,k)|^{2}d\xi\right)^{\frac{1}{2}}\left(\sum_{|k|\leq N}1\right)^{\frac{1}{2}}\nonumber\\
&&\leq 2C|t|N^{2}\left(\frac{\pi^{\frac{d}{2}}}{\Gamma(\frac{d}{2}+1)}N^{d}\right)^{\frac{1}{2}}
\left(\frac{\pi^{\frac{m}{2}}}{\Gamma(\frac{m}{2}+1)}N^{m}\right)^{\frac{1}{2}}\left(\sum_{|k|\leq N}\int_{|\xi|\leq N}|\mathscr{F}_{xy}f(\xi,k)|^{2}d\xi\right)^{\frac{1}{2}}\nonumber\\
&&\leq C|t|N^{2}\left(\frac{\pi^{\frac{d}{2}}}{\Gamma(\frac{d}{2}+1)}N^{d}
\frac{\pi^{\frac{m}{2}}}{\Gamma(\frac{m}{2}+1)}N^{m}+\sum_{|k|\leq N}\int_{|\xi|\leq N}|\mathscr{F}_{xy}f(\xi,k)|^{2}d\xi\right)\nonumber\\
&&\leq  C|t|N^{2}\left(\frac{\pi^{\frac{d}{2}}N^{d}}{\Gamma(\frac{d}{2}+1)}
\frac{\pi^{\frac{m}{2}}N^{m}}{\Gamma(\frac{m}{2}+1)}+\|f\|_{H^{s}}^{2}\right).\label{4.06}
\end{eqnarray}
Taking $t\rightarrow0$ in \eqref{4.06} yields \eqref{4.03}.

\noindent In order to prove  \eqref{4.04}, it suffices to prove that for any $\alpha_{4}>0$
\begin{eqnarray}
&&|X_{1}|:=\left|\left\{(x,y)\in B^{d}(0,1)\times\T^{m}:\sup_{0<t\leq1}
\left|e^{it\Delta}K_{2}-K_{2}\right|>\alpha_{4}\right\}\right|=0.\label{4.07}
\end{eqnarray}
Note that
\begin{eqnarray}
&&|X_{1}|\leq \left|\left\{(x,y)\in B^{d}(0,1)\times\T^{m}:\sup_{0<t\leq1}
\left|e^{it\Delta}K_{2}\right|>\frac{\alpha_{4}}{2}\right\}\right|\nonumber\\
&&\qquad+\left|\left\{(x,y)\in B^{d}(0,1)\times\T^{m}:\sup_{0<t\leq1}\left|K_{2}\right|>\frac{\alpha_{4}}{2}\right\}\right|\nonumber\\
&&:=|X_{11}|+|X_{12}|,\label{4.08}
\end{eqnarray}
where
\begin{eqnarray*}
&&X_{11}=\left\{(x,y)\in B^{d}(0,1)\times\T^{m}:\sup_{0<t\leq1}\left|e^{it\Delta}K_{2}\right|>\frac{\alpha_{4}}{2}\right\},\\
&&X_{12}=\left\{(x,y)\in B^{d}(0,1)\times\T^{m}:\sup_{0<t\leq1}\left|K_{2}\right|>\frac{\alpha_{4}}{2}\right\}.
\end{eqnarray*}
For $X_{11}$, by using Chebyshev inequality and Lemmas \ref{lem2.4} and \ref{lem2.5}, we have
\begin{eqnarray}
&&|X_{11}|=\int_{X_{11}}dxdy\leq 2^{p}\frac{\left\|\sup\limits_{0<t\leq1}\left|e^{it\Delta}K_{2}\right|\right\|_{L^{p}(B^{d}(0,1)\times\ST^{m})}^{p}}{\alpha_{4}^{p}}\nonumber\\
&&\leq C2^{p}\frac{\left(\sum\limits_{|k|\geq N+1}\int_{\SR^{d}}\langle(\xi,k)\rangle^{2s}|\mathscr{F}_{xy}f(\xi,k)|^{2}d\xi\right)^{\frac{p}{2}}}{\alpha_{4}^{p}}\leq C\frac{\epsilon^{p}}{\alpha_{4}^{p}}.\label{4.09}
\end{eqnarray}
For $X_{12}$, by using Chebyshev inequality and Lemma \ref{lem2.4}, we have
\begin{eqnarray}
&&|X_{12}|=\int_{X_{12}}dxdy\leq 4\frac{\left\|K_{2}\right\|_{L^{2}(B^{d}(0,1)\times\ST^{m})}^{2}}{\alpha_{4}^{2}}\nonumber\\
&&\leq 4C\frac{\sum\limits_{|k|\geq N+1}\int_{\SR^{d}}\langle(\xi,k)\rangle^{2s}|\mathscr{F}_{xy}f(\xi,k)|^{2}d\xi}{\alpha_{4}^{2}}\leq C\frac{\epsilon^{2}}{\alpha_{4}^{2}}.\label{4.010}
\end{eqnarray}
Combining \eqref{4.08} and \eqref{4.09} with \eqref{4.010}, we obtain
\begin{eqnarray}
&&|X_{1}|\leq C\left(\frac{\epsilon^{p}}{\alpha_{4}^{p}}+\frac{\epsilon^{2}}{\alpha_{4}^{2}}\right).\label{4.011}
\end{eqnarray}
From \eqref{4.011}, we have that \eqref{4.07} is valid.

\noindent In order to prove \eqref{4.05}, it suffices to prove that for any $\alpha_{5}>0$
\begin{eqnarray}
&&|X_{2}|:=\left|\left\{(x,y)\in B^{d}(0,1)\times\T^{m}:\sup_{0<t\leq1}\left|e^{it\Delta}K_{3}-K_{3}\right|>\alpha_{5}\right\}\right|=0.\label{4.012}
\end{eqnarray}
Observe that
\begin{eqnarray}
&&|X_{2}|\leq \left|\left\{(x,y)\in B^{d}(0,1)\times\T^{m}:\sup_{0<t\leq1}\left|e^{it\Delta}K_{3}\right|>\frac{\alpha_{5}}{2}\right\}\right|\nonumber\\
&&\qquad+\left|\left\{(x,y)\in B^{d}(0,1)\times\T^{m}:\sup_{0<t\leq1}\left|K_{3}\right|>\frac{\alpha_{5}}{2}\right\}\right|\nonumber\\
&&:=|X_{21}|+|X_{22}|,\label{4.013}
\end{eqnarray}
where
\begin{eqnarray*}
&&X_{21}=\left\{(x,y)\in B^{d}(0,1)\times\T^{m}:\sup_{0<t\leq1}\left|e^{it\Delta}K_{3}\right|>\frac{\alpha_{5}}{2}\right\},\\
&&X_{22}=\left\{(x,y)\in B^{d}(0,1)\times\T^{m}:\sup_{0<t\leq1}\left|K_{3}\right|>\frac{\alpha_{5}}{2}\right\}.
\end{eqnarray*}
For $X_{21}$, by using Chebyshev inequality and Lemmas \ref{lem2.4} and \ref{lem2.5}, we have
\begin{eqnarray}
&&|X_{21}|=\int_{X_{21}}dxdy\leq 2^{p}
\frac{\left\|\sup\limits_{0<t\leq1}\left|e^{it\Delta}K_{3}\right|\right\|_{L^{p}(B^{d}(0,1)\times\ST^{m})}^{p}}{\alpha_{5}^{p}}\nonumber\\
&&\leq C2^{p}\frac{\left(\sum\limits_{|k|\leq N}\int_{|\xi|\geq N+1}\langle(\xi,k)\rangle^{2s}|\mathscr{F}_{xy}f(\xi,k)|^{2}d\xi\right)
^{\frac{p}{2}}}{\alpha_{5}^{p}}\leq C\frac{\epsilon^{p}}{\alpha_{5}^{p}}.\label{4.014}
\end{eqnarray}
For $X_{22}$, by using Chebyshev inequality and Lemma \ref{lem2.4}, we have
\begin{eqnarray}
&&|X_{22}|=\int_{X_{22}}dxdy\leq 4\frac{\left\|K_{3}\right\|_{L^{2}(B^{d}(0,1)\times\ST^{m})}^{2}}{\alpha_{5}^{2}}\nonumber\\
&&\leq 4C\frac{\sum\limits_{|k|\leq N}\int_{|\xi|\geq N+1}\langle(\xi,k)\rangle^{2s}|\mathscr{F}_{xy}f(\xi,k)|^{2}d\xi}{\alpha_{5}^{2}}\leq C\frac{\epsilon^{2}}{\alpha_{5}^{2}}.\label{4.015}
\end{eqnarray}
Combining \eqref{4.013} and \eqref{4.014} with \eqref{4.015}, we obtain
\begin{eqnarray}
&&|X_{2}|\leq C\left(\frac{\epsilon^{p}}{\alpha_{5}^{p}}+\frac{\epsilon^{2}}{\alpha_{5}^{2}}\right).\label{4.016}
\end{eqnarray}
It follows from \eqref{4.016} that \eqref{4.012} is valid.

The proof of Theorem \ref{Theorem1} is completed.

\section{Proof of Theorem  1.2}

\setcounter{equation}{0}

 \setcounter{Theorem}{0}

\setcounter{Lemma}{0}

\setcounter{Proposition}{0}

\setcounter{section}{5}
In this section, we prove Theorem \ref{Theorem2}.

\noindent{\bf Proof of Theorem \ref{Theorem2}.} By using Lemma \ref{lem3.2}, for all $\epsilon>0$, $\alpha\geq 2Ce\epsilon^{2}\left(\ln\left(\frac{C_{1}}{\epsilon}\right)\right)^{\frac{d+m}{2}}$ and $|t|\leq \frac{\epsilon^{2}}{M_{1}^{2}\|f\|_{L_{xy}^{2}}}$, we have
\begin{eqnarray}
&&(\mathbb{P}\times\tilde{\mathbb{P}})(\Omega_{1}^{c})\leq C_{1}e^{-\left(\frac{\alpha}{Ce\left(\epsilon^{2}+|t|M_{1}^{2}\|f\|_{L_{xy}^{2}}\right)}\right)^{\frac{2}{d+m}}}
\leq C_{1}e^{-\left(\frac{\alpha}{Ce2\epsilon^{2}}\right)^{\frac{2}{d+m}}}\leq \epsilon,\label{5.01}
\end{eqnarray}
where
\begin{eqnarray*}
&&\Omega_{1}^{c}=\{(\omega,\tilde{\omega})\in\Omega\times\tilde{\Omega}:|e^{it\Delta}f^{\omega,\tilde{\omega}}-f^{\omega,\tilde{\omega}}|>\alpha\}.
\end{eqnarray*}
It follows from \eqref{5.01} that
\begin{eqnarray}
&&\lim_{t\rightarrow0}(\mathbb{P}\times\tilde{\mathbb{P}})
\left(\left\{(\omega,\tilde{\omega})\in\Omega\times\tilde{\Omega}:
|e^{it\Delta}f^{\omega,\tilde{\omega}}-f^{\omega,\tilde{\omega}}|>\alpha\right\}\right)=0.\label{5.02}
\end{eqnarray}

The proof of Theorem \ref{Theorem2} is completed.

\bigskip

\section{Proof of Theorem  1.3}

\setcounter{equation}{0}

 \setcounter{Theorem}{0}

\setcounter{Lemma}{0}

\setcounter{Proposition}{0}

\setcounter{section}{6}

In this section, we prove Theorem \ref{Theorem3}.

\noindent{\bf Proof of Theorem \ref{Theorem3}.} Note that
\begin{eqnarray}
&&|e^{it\Delta}f_{n}^{\omega,\tilde{\omega}}|^{2}-|f_{n}^{\omega,\tilde{\omega}}|^{2}\nonumber\\
&&=\left(e^{it\Delta}f_{n}^{\omega,\tilde{\omega}}-f_{n}^{\omega,\tilde{\omega}}\right)
e^{-it\Delta}\overline{f_{n}^{\omega,\tilde{\omega}}}
+\left(e^{-it\Delta}\overline{f_{n}^{\omega,\tilde{\omega}}}
-\overline{f_{n}^{\omega,\tilde{\omega}}}\right)f_{n}^{\omega,\tilde{\omega}}\nonumber\\
&&=I_{1}+I_{2},\label{6.01}
\end{eqnarray}
where
\begin{eqnarray*}
&&I_{1}=\left(e^{it\Delta}f_{n}^{\omega,\tilde{\omega}}-f_{n}^{\omega,\tilde{\omega}}\right)
e^{-it\Delta}\overline{f_{n}^{\omega,\tilde{\omega}}},\\
&&I_{2}=\left(e^{-it\Delta}\overline{f_{n}^{\omega,\tilde{\omega}}}-\overline{f_{n}^{\omega,\tilde{\omega}}}\right)f_{n}^{\omega,\tilde{\omega}}.
\end{eqnarray*}
By using \eqref{6.01}, Lemmas \ref{lem3.1}, \ref{lem3.3}, \ref{lem3.5} and \ref{lem3.6},  Minkowski and H\"older inequalities,
for $\forall \epsilon>0$,   $\exists\delta>0$ satisfying $|t|<\delta<\epsilon^{2}/M_{2}^{2}$, we have
\begin{eqnarray}
&&\left\|\sum_{n=1}^{\infty}a_{n}g_{n}^{(3)}(\overline{\omega})|e^{it\Delta}f_{n}^{\omega,\tilde{\omega}}|^{2}
-\sum_{n=1}^{\infty}a_{n}g_{n}^{(3)}(\overline{\omega})|f_{n}^{\omega,\tilde{\omega}}|^{2}\right\|
_{L_{\omega\tilde{\omega}\overline{\omega}}^{p}(\Omega\times\tilde{\Omega}\times\overline{\Omega})}\nonumber\\
&&=\left\|\sum_{n=1}^{\infty}a_{n}g_{n}^{(3)}(\overline{\omega})(I_{1}+I_{2})\right\|
_{L_{\omega\tilde{\omega}\overline{\omega}}^{p}(\Omega\times\tilde{\Omega}\times\overline{\Omega})}\nonumber\\
&&\leq \left\|\sum_{n=1}^{\infty}a_{n}g_{n}^{(3)}(\overline{\omega})I_{1}\right\|
_{L_{\omega\tilde{\omega}\overline{\omega}}^{p}(\Omega\times\tilde{\Omega}\times\overline{\Omega})}
+\left\|\sum_{n=1}^{\infty}a_{n}g_{n}^{(3)}(\overline{\omega})I_{2}\right\|
_{L_{\omega\tilde{\omega}\overline{\omega}}^{p}(\Omega\times\tilde{\Omega}\times\overline{\Omega})}\nonumber\\
&&\leq Cp^{\frac{1}{2}}\left(\left\|a_{n}I_{1}\right\|
_{L_{\omega\tilde{\omega}}^{p}(\Omega\times\tilde{\Omega})\ell_{n}^{2}}+
\left\|a_{n}I_{2}\right\|
_{L_{\omega\tilde{\omega}}^{p}(\Omega\times\tilde{\Omega})\ell_{n}^{2}}\right)\nonumber\\
&&\leq Cp^{\frac{1}{2}}\left(\left\|a_{n}I_{1}\right\|
_{\ell_{n}^{2}L_{\omega\tilde{\omega}}^{p}(\Omega\times\tilde{\Omega})}+
\left\|a_{n}I_{2}\right\|
_{\ell_{n}^{2}L_{\omega\tilde{\omega}}^{p}(\Omega\times\tilde{\Omega})}\right)\nonumber\\
&&=Cp^{\frac{1}{2}}\left\|a_{n}
\left(e^{it\Delta}f_{n}^{\omega,\tilde{\omega}}-f_{n}^{\omega,\tilde{\omega}}\right)
e^{-it\Delta}\overline{f_{n}^{\omega,\tilde{\omega}}}\right\|
_{\ell_{n}^{2}L_{\omega\tilde{\omega}}^{p}(\Omega\times\tilde{\Omega})}\nonumber\\
&&\quad+Cp^{\frac{1}{2}}
\left\|a_{n}\left(e^{-it\Delta}\overline{f_{n}^{\omega,\tilde{\omega}}}
-\overline{f_{n}^{\omega,\tilde{\omega}}}\right)f_{n}^{\omega,\tilde{\omega}}\right\|
_{\ell_{n}^{2}L_{\omega\tilde{\omega}}^{p}(\Omega\times\tilde{\Omega})}\nonumber\\
&&\leq Cp^{\frac{1}{2}}\left\|a_{n}
\left\|e^{it\Delta}f_{n}^{\omega,\tilde{\omega}}-f_{n}^{\omega,\tilde{\omega}}\right\|_{L_{\omega\tilde{\omega}}^{2p}(\Omega\times\tilde{\Omega})}
\|e^{-it\Delta}\overline{f_{n}^{\omega,\tilde{\omega}}}\|_{L_{\omega\tilde{\omega}}^{2p}(\Omega\times\tilde{\Omega})}\right\|
_{\ell_{n}^{2}}\nonumber\\
&&\quad+Cp^{\frac{1}{2}}
\left\|a_{n}\left\|e^{-it\Delta}\overline{f_{n}^{\omega,\tilde{\omega}}}-\overline{f_{n}^{\omega,\tilde{\omega}}}
\right\|_{L_{\omega\tilde{\omega}}^{2p}(\Omega\times\tilde{\Omega})}
\|f_{n}^{\omega,\tilde{\omega}}\|_{L_{\omega\tilde{\omega}}^{2p}(\Omega\times\tilde{\Omega})}\right\|
_{\ell_{n}^{2}}\nonumber\\
&&\leq Cp^{\frac{2(d+m)+1}{2}}\epsilon^{2}(\|\gamma_{0}\|_{\mathfrak{S}^{2}}+1).\label{6.02}
\end{eqnarray}
It follows from \eqref{6.02} and Lemma \ref{lem3.4} that \eqref{1.022} is valid.

The proof of Theorem \ref{Theorem3} is completed.

\bigskip
\bigskip
\bigskip

\leftline{\large \bf Acknowledgments}
Wei Yan is supported by the Natural Science Foundation of Henan province under the grant number of 262300421062 and the National Natural Science Foundation of China under the grant number of  12571256.

\bigskip

\leftline{\large \bf Data Availability}

 There is no data used in this article.

\bigskip

\leftline{\large \bf Declarations}

{\bf Conflict of interest} The authors states that there is no Conflict of interest.

\end{document}